\documentclass[a4paper,12pt]{amsart}

\usepackage[colorlinks=true,linkcolor=magenta,citecolor=cyan,urlcolor=olive]{hyperref}
\usepackage{amsmath,amssymb,amsxtra,cleveref,paralist,mathrsfs,upgreek,xcolor}
\usepackage[top=2cm,bottom=2cm,left=3cm,right=3cm]{geometry}

\newtheorem{theorem}{Theorem}
\newtheorem{hypothesis}[theorem]{Hypothesis}
\newtheorem{proposition}[theorem]{Proposition}
\newtheorem{lemma}[theorem]{Lemma}
\newtheorem{corollary}[theorem]{Corollary}

\newcommand{\e}{\mathrm e}
\renewcommand{\i}{\mathrm i}
\newcommand{\bR}{\mathbb R}
\newcommand{\bH}{\mathbb H}
\newcommand{\Id}{\mathrm{Id}}
\newcommand{\supp}{\operatorname{supp}}
\newcommand{\bZ}{\mathbb Z}
\newcommand{\0}{\mathbf 0}
\renewcommand{\d}{\mathrm d}
\newcommand{\bg}{\mathbf g}
\newcommand{\arcosh}{\operatorname{arcosh}}
\newcommand{\bc}{\mathbf c}
\newcommand{\Real}{\operatorname{Re}}
\newcommand{\Imaginary}{\operatorname{Im}}
\newcommand{\1}{\mathbf 1}
\newcommand{\cU}{\mathcal U}
\newcommand{\cV}{\mathcal V}
\newcommand{\tchi}{\widetilde\chi}
\newcommand{\cT}{\mathcal T}
\newcommand{\cR}{\mathcal R}
\newcommand{\cZ}{\mathcal Z}
\newcommand{\cY}{\mathcal Y}
\newcommand{\ta}{\widetilde a}
\newcommand{\Hess}{\operatorname{Hess}}
\newcommand{\trans}{\mathsf T}
\newcommand{\bk}{\mathbf k}
\newcommand{\tcR}{\widetilde{\mathcal R}}
\newcommand{\hf}{\widehat f}

\newcommand{\spec}{\operatorname{spec}}
\newcommand{\bC}{\mathbb C}
\newcommand{\pv}{\operatorname{p.v.}}
\newcommand{\sgn}{\operatorname{sgn}}

\numberwithin{theorem}{section}
\numberwithin{equation}{section}

\allowdisplaybreaks

\title{Local smoothing estimates for the wave equation on hyperbolic spaces}
\author[Y. Wang and L. Yan]{Yunxiang Wang and Lixin Yan}
\address{Yunxiang Wang, Department of Mathematics, Sun Yat-sen University, Guangzhou, 510275, P. R. China}
\email{\href{mailto: wangyx677@mail.sysu.edu.cn}{wangyx677@mail.sysu.edu.cn}}
\address{Lixin Yan, Department of Mathematics, Sun Yat-sen University, Guangzhou, 510275, P. R. China}
\email{\href{mailto: mcsylx@mail.sysu.edu.cn}{mcsylx@mail.sysu.edu.cn}}
\date{\today}

\begin{document}

\begin{abstract}
    Let $\mathbb H^n$ $(n\geq 2)$ be the $n$-dimensional hyperbolic space and $\Delta_{\mathbb H^n}$ be the Laplace--Beltrami operator on $\mathbb H^n$. Suppose $u=u(t,\cdot)$ is the solution to the wave equation $\partial^2_tu-\left(\Delta_{\mathbb H^n}+\tfrac{(n-1)^2}4\operatorname{Id}\right)u=0$ with initial data $(u,\partial_tu)\big|_{t=0}=(f,g)$. Set $p_n=2n/(n-1)$. In this article we show that the Euclidean local smoothing estimate at $p=p_n$ with an arbitrarily small Sobolev loss implies the corresponding estimate 
    \begin{align*}
        \left(\int_T^{T+1}\|u(t,\cdot)\|^{p_n}_{L^{p_n}(\mathbb H^n)}\d t\right)^{\frac1{p_n}}
        &\lesssim_\gamma\mathrm e^{\frac T{p_n}}\left(\|(-\Delta_{\mathbb H^n})^{\frac\gamma2}f\|_{L^{p_n}(\mathbb H^n)}\right.\\
        &\qquad\qquad\qquad+\left.\|(-\Delta_{\mathbb H^n})^{\frac{\gamma-1}2}g\|_{L^{p_n}(\mathbb H^n)}\right)
    \end{align*}
    for all $T\geq 0$ and $\gamma>0$ on $\bH^n$. Moreover, the exponential growth rate $\e^{T/p_n}$ is optimal.
\end{abstract}

\maketitle

\section{Introduction}

Let $\bH^n$ be the $n$-dimensional hyperbolic space with $n\geq 2$ and $\Delta_{\bH^n}$ be the Laplace--Beltrami operator on $\bH^n$. Recall that on $L^2(\bH^n)$, $\spec \Delta_{\bH^n}\subset \left(-\infty,-\tfrac{(n-1)^2}4\right]$. Let $u=u(t,\cdot)$ be the solution to the shifted wave equation
\begin{align}\label{eq:S1hyperwave}
    \partial^2_tu-\left(\Delta_{\mathbb H^n}+\frac{(n-1)^2}4\operatorname{Id}\right)u=0,\qquad u\big|_{t=0}=f,\qquad \partial_tu\big|_{t=0}=g. 
\end{align}
Then, a priori for $f,g\in C^\infty_c(\bH^n)$, $u$ is given by
\begin{align*}
    u(t,x)=\cos(tD)(f)(x)+\frac{\sin(tD)}D(g)(x),
\end{align*}
where
\begin{align*}
    D=\sqrt{-\Delta_{\bH^n}-\frac{(n-1)^2}4\Id}.
\end{align*}

For $1<p<\infty$, define
\begin{align*}
    \alpha(p,n):=(n-1)\left|\frac12-\frac1p\right|.
\end{align*}
Ionescu \cite{Ion00FIO} showed that for $t\in\bR\setminus\{0\}$ the solution $u$ satisfies
\begin{align*}
    \|u(t,\cdot)\|_{L^p(\bH^n)}\lesssim \e^{\alpha(p,n)\,|t|}\Big(\|f\|_{W^p_{\alpha(p,n)}(\bH^n)}+(1+|t|)\|g\|_{W^p_{\alpha(p,n)-1}(\bH^n)}\Big),
\end{align*}
where the Sobolev norm $\|\cdot\|_{W^p_\alpha(\bH^n)}$ is defined by
\begin{align*}
    \|\varphi\|_{W^p_\alpha(\bH^n)}:=\big\|(-\Delta_{\bH^n})^{\frac\alpha2}(\varphi)\big\|_{L^p(\bH^n)}.
\end{align*}
Moreover, the exponential growth rate $\e^{\alpha(p,n)\,|t|}$ is optimal.

Set
\begin{align*}
    p_n=\frac{2n}{n-1}.
\end{align*}
In terms of radial $f$ and $g=0$, Chen et al. \cite{CDWY26radial} obtained the following estimate regarding the solution $u$ to \eqref{eq:S1hyperwave} for $p_n\leq p<\infty$ and $\gamma>\alpha(p,n)-1/p$:
\begin{align}\label{eq:S1CDWY}
    \left(\int_T^{T+1}\|u(t,\cdot)\|^p_{L^p(\bH^n)}\d t\right)^{\frac1p}\lesssim_{p,\gamma}\e^{\alpha(p,n)\,T}\|f\|_{W^p_{\gamma}(\bH^n)}.
\end{align}
Moreover, they conjectured that \eqref{eq:S1CDWY} still holds for arbitrary $f$ \cite[Remark~4.2(ii)]{CDWY26radial}.

The purpose of this article is to deduce the above conjectured estimate for general $f$ from the following Euclidean sharp local smoothing estimate.
\begin{hypothesis}\label{hypo:EuLS}
    For all $\varepsilon>0$,
    \begin{align*}
        \left(\int_1^2\|\e^{\i t\sqrt{-\Delta_{\bR^n}}}(h)\|^{p_n}_{L^{p_n}(\bR^n)}\d t\right)^{\frac1{p_n}}\lesssim_\varepsilon \|h\|_{W^{p_n}_\varepsilon(\bR^n)}.
    \end{align*}
    Here $\|\varphi\|_{W^p_\alpha(\bR^n)}$ denotes the classical inhomogeneous Sobolev norm of $\varphi$ on $\bR^n$ given by $\|(\Id-\Delta_{\bR^n})^{\alpha/2}(\varphi)\|_{L^p(\bR^n)}$.
\end{hypothesis}

Our main result is the following theorem.
\begin{theorem}\label{thm:main}
    Suppose Hypothesis~\ref{hypo:EuLS} holds. Then for $\gamma>0$ and $T\geq 0$, the solution $u$ to \eqref{eq:S1hyperwave} satisfies
    \begin{align}\label{eq:S1LS}
        \left(\int_T^{T+1}\|u(t,\cdot)\|^{p_n}_{L^{p_n}(\bH^n)}\d t\right)^{\frac1{p_n}}
        \lesssim_\gamma\e^{\frac T{p_n}}\left(\|f\|_{W^{p_n}_\gamma(\bH^n)}+\|g\|_{W^{p_n}_{\gamma-1}(\bH^n)}\right).
    \end{align}

    Moreover, the exponential growth rate $\e^{T/p_n}$ is optimal.
\end{theorem}

As noted in \cite[Remark~4.2(ii)]{CDWY26radial}, combining local smoothing estimates for Fourier integral operators with Ionescu's localization argument yields a local smoothing estimate with bound
\begin{align*}
    \e^{(n-1)\left(\frac32-\frac1p\right)T}=\e^{(n-1)T}\,\e^{\alpha(p,n)T},
\end{align*}
which exceeds the conjectured factor by $\e^{(n-1)T}$. This argument also leaves open whether the critical exponent $p_n$ can be reached for $n\geq 3$. Under Hypothesis~\ref{hypo:EuLS}, Theorem~\ref{thm:main} establishes \eqref{eq:S1LS} at $p=p_n$ for general initial data $(f,g)$, with the conjectured bound $\e^{\alpha(p_n,n)\,T}=\e^{T/p_n}$.
\smallskip

% In 1991, Sogge \cite{Sog91localsmoothing} observed that, for the wave equation in the plane, averaging in time yields a gain in Sobolev regularity over the fixed-time estimates of Miyachi \cite{Miy80wave} and Peral \cite{Per80wave}. He conjectured the optimal gain in every dimension $n\geq 2$ and also showed that the conjectured estimate implies the Bochner--Riesz conjecture. The resulting implications for the Fourier restriction conjecture and the Kakeya conjecture are discussed in \cite{Tao99BR} and \cite{Mar15book}, respectively. Hypothesis~\ref{hypo:EuLS} takes the exact form of Sogge's local smoothing conjecture at $p=p_n$ (see \cite[(4.5)]{Sog91localsmoothing}). In dimension two it was resolved by Guth, Wang and Zhang \cite{GWZ20localsmoothing}. Theorem~\ref{thm:main} therefore yields the $L^4$ local smoothing estimate on $\bH^2$. In every dimension $n\geq 2$, Hypothesis~\ref{hypo:EuLS} is stated in \cite[Theorem~1.1]{Ope26localsmoothing}.
Hypothesis~\ref{hypo:EuLS} is Sogge's local smoothing conjecture at the critical exponent $p=p_n$ (see \cite[(4.5)]{Sog91localsmoothing}). In 1991, Sogge observed that, for the wave equation in the plane, averaging in time yields a gain in Sobolev regularity over the fixed-time estimates of Miyachi \cite{Miy80wave} and Peral \cite{Per80wave}. He conjectured the optimal gain in every dimension $n\geq 2$ and also showed that the conjectured estimate implies the Bochner--Riesz conjecture. The resulting implications for the Fourier restriction conjecture and the Kakeya conjecture are discussed in \cite{Tao99BR} and \cite{Mar15book}, respectively.

In dimension two, Guth, Wang and Zhang \cite{GWZ20localsmoothing} proved the conjecture. Theorem~\ref{thm:main} therefore yields the $L^4$ local smoothing estimate on $\bH^2$. In every dimension $n\geq 2$, Hypothesis~\ref{hypo:EuLS} is stated in \cite[Theorem~1.1]{Ope26localsmoothing}.
\smallskip

To show Theorem~\ref{thm:main}, we first treat the cosine propagator $\cos(tD)$ in the upper half-space model of $\bH^n$. On bounded time intervals, the unit speed propagation property (\cite[p. 36]{Sog14book}) allows us to localize the solution $u$ to \eqref{eq:S1hyperwave} to hyperbolic balls of fixed radius. We then change the spacetime variables to identify the localized solution on $\bH^n$ with a Euclidean wave. For large $T$, we split the part of the kernel near $d(x,y)=t$ and estimate the remainder separately. We decompose the main term into localized kernels according to frequency and by the $\bR_+$-component of $y^{-1}x$ in the upper half-space model. After changing the coordinates, we obtain that these localized kernels have a quadratic defining function and can be rewritten as the Schwartz kernels of Fourier integral operators. An anisotropic change of variables relates their phases to the Euclidean half-wave phases $x\cdot\xi\pm t|\xi|$. This finishes the proof of the estimate for the cosine propagator. Finally, we apply a localized Hilbert transform in time to obtain the estimate for the sine propagator $\tfrac{\sin tD}D$.
\smallskip

Theorem~\ref{thm:main} has the following consequence.
\begin{corollary}\label{coro:main}
    Suppose Hypothesis~\ref{hypo:EuLS} holds. Then for all $T\geq 0$, $2<p<\infty$ and
    \begin{align}\label{eq:S1gamma}
        \gamma>\max\!\left\{0,\alpha(p,n)-\frac1p\right\},
    \end{align}
    the solution to \eqref{eq:S1hyperwave} satisfies
    \begin{align*}
        \left(\int_T^{T+1}\|u(t,\cdot)\|^p_{L^p(\bH^n)}\d t\right)^{\frac1p}
        \lesssim_{p,\gamma}\e^{\alpha(p,n)\,T}\Big(\|f\|_{W^p_\gamma(\bH^n)}+\|g\|_{W^p_{\gamma-1}(\bH^n)}\Big).
    \end{align*}

    Moreover, the exponential growth rate $\e^{\alpha(p,n)\,T}$ is optimal.
\end{corollary}

The rest of this article is organized as follows. Section~\ref{sec:2} collects basic facts about the upper half-space model of $\bH^n$ as well as kernel estimates for the cosine propagator. Sections~\ref{sec:3} and~\ref{sec:4} treat the cosine propagator on bounded time intervals and on unit intervals at large times, respectively. Finally Section~\ref{sec:5} completes the proofs of Theorem~\ref{thm:main} and Corollary~\ref{coro:main}.

\section{Preliminaries}\label{sec:2}

In this section, we recall basic facts about the upper half-space model of the hyperbolic space $\bH^n$, as well as properties of the convolution kernels of cosine wave propagators. 

\subsection{The upper half-space model}

The hyperbolic space $\bH^n$ can be identified with $\bR^{n-1}\rtimes \bR_+$, equipped with the group law
\begin{align*}
    (v,X)\cdot(w,Y)=(v+Xw,XY),\qquad (v,X),(w,Y)\in\bH^n.
\end{align*}
We denote the identity element by $\0:=(0,1)$. In this model the left-invariant Riemannian metric reads
\begin{align*}
    \bg_{\bH^n}=X^{-2}(\d v^2+\d X^2).
\end{align*}
The induced geodesic distance and the Riemannian measure are both invariant under left translation and are respectively given by
\begin{align}\label{eq:S2defgeodis}
    d\big((v,X),(w,Y)\big)=\arcosh \frac{X^2+Y^2+|v-w|^2}{2XY}
\end{align}
and
\begin{align*}
    \d V(v,X)=X^{-n}\d v\d X.
\end{align*}
In particular, if $\phi(v,X)=-\log X$, then
\begin{align}\label{eq:S2comlogdis}
    |\phi(y^{-1}x)|=|\phi(x)-\phi(y)|\leq d(x,y).
\end{align}
The Laplace--Beltrami operator also commutes with left translations and is given by
\begin{align*}
    \Delta_{\bH^n}=X^2(\partial_X^2+\Delta_v)+(2-n)X\partial_X.
\end{align*}
Recall that on $L^2(\d V)$, $\operatorname{spec}\Delta_{\bH^n}\subset(-\infty,-(n-1)^2/4]$. We further set
\begin{align*}
    D:=\sqrt{-\Delta_{\bH^n}-\frac{(n-1)^2}4\Id}.
\end{align*}

\subsection{Convolution kernels of the cosine wave propagators}

Let
\begin{align}\label{eq:S2sphdef}
    \varphi_\lambda(r):=\frac{2^{\frac{n-3}2}\Gamma\!\left(\frac n2\right)}{\sqrt{\uppi}\,\Gamma\!\left(\frac{n-1}2\right)}(\sinh r)^{2-n}\int_{-r}^r\e^{\i\lambda\tau}(\cosh r-\cosh\tau)^{\frac{n-3}2}\d \tau
\end{align}
be the spherical function on $\bH^n$ normalized by $\varphi_\lambda(0)=1$. It follows from \cite[(2.15) and (2.16)]{CDWY26radial} that the convolution kernel $K^s_t$ of $(-\Delta_{\bH^n})^{-s/2}\cos(tD)$, i.e.,
\begin{align*}
    (-\Delta_{\bH^n})^{-\frac s2}\cos(tD)(f)(x)=\int_{\bH^n}f(y)\,K^s_t(d(x,y))\,\d V(y),
\end{align*}
is given by
\begin{align}\label{eq:S2kerinvFou}
    K^s_t(r)=\frac{2^{n-3}\Gamma(\frac n2)}{\uppi^{\frac n2+1}}\int_0^\infty \cos(t\lambda)\,m^s(\lambda)\,\varphi_\lambda(r)\,\d \lambda,
\end{align}
where
\begin{align*}
    m^s(\lambda)=\frac{\left(\lambda^2+\frac{(n-1)^2}4\right)^{-\frac s2}}{\bc(\lambda)\, \bc(-\lambda)},
\end{align*}
$\bc$ is the Harish-Chandra function given by
\begin{align*}
    \bc(\lambda)=\frac{2^{n-2}\Gamma(\frac n2)}{\sqrt{\uppi}}\frac{\Gamma(\i\lambda)}{\Gamma(\frac{n-1}2+\i\lambda)}.
\end{align*}
We have the following oscillatory integral expression for $K^s_t$.
\begin{lemma}\label{lem:S2kerexp}
    For $r\geq 1$, we can rewrite
    \begin{align*}
        K^s_t(r)=C_n\,\e^{-\frac{n-1}2r}\int_{\bR}\big(\e^{\i\lambda(r+t)}+\e^{\i\lambda(r-t)}\big)\,b^s(\lambda,\e^{-2r})\,\d\lambda,
    \end{align*}
    where for $0<q\leq \e^{-2}$, $b^s(\cdot,q)$ is holomorphic in the strip $\{\lambda\in\bC:|\Imaginary \lambda|<(n-1)/2\}$ satisfying
    \begin{align*}
        |\partial^k_\lambda\partial^\ell_qb^s(\lambda,q)|\lesssim_{k,\ell,s,\vartheta}(1+|\Real\lambda|)^{\frac{n-1}2-s-k},\qquad |\Imaginary\lambda|\leq\vartheta<\frac{n-1}2.
    \end{align*}
\end{lemma}
\begin{proof}
    It follows from the Harish--Chandra expansion (cf. \cite[(8) and (10)]{APV12wave}) that for $\lambda\in\bR\setminus\{0\}$,
    \begin{align}\label{eq:S2HarCha}
        \varphi_\lambda(r)=\bc(\lambda)\,\Psi_\lambda(r)+\bc(-\lambda)\,\Psi_{-\lambda}(r),
    \end{align}
    where
    \begin{align}\label{eq:S2Psi}
        \Psi_\lambda(r)=(2\sinh r)^{\i\lambda-\frac{n-1}2}F\!\left(\frac{n-1}4-\i\frac\lambda2,\frac{3-n}4-\i\frac\lambda2;1-\i\lambda;-\frac1{(\sinh r)^2}\right)
    \end{align}
    and $F$ is the Gauss hypergeometric function. In addition, we can rewrite
    \begin{align}\label{eq:S2Psiasy}
        \Psi_\lambda(r)=(2\sinh r)^{-\frac{n-1}2}\e^{\i \lambda r}\sum_{\ell=0}^\infty c_\ell(\lambda)\,\e^{-2\ell r}
    \end{align}
    where $c_\ell$ satisfy for $|\Real\lambda|$ sufficiently large and $|\Imaginary\lambda|\leq\vartheta$,
    \begin{align}\label{eq:S2clsymest}
        c_0(\lambda)\equiv 1,\qquad|\partial^kc_\ell(\lambda)|\lesssim_k \ell^\nu\,(1+|\lambda|)^{-1-k}\ (\ell\in\bZ_+\text{ and }k\in\bZ_{\geq 0})
    \end{align}
    and $\nu>0$ is a constant independent of $\ell$, see \cite[Lemma~2.1]{APV12wave}. Comparing \eqref{eq:S2Psi} with \eqref{eq:S2Psiasy}, we have
    \begin{align*}
        \sum_{\ell=0}^\infty c_\ell(\lambda)\,q^\ell=(1-q)^{\i\lambda}F\!\left(\frac{n-1}4-\i\frac\lambda2,\frac{3-n}4-\i\frac\lambda2;1-\i\lambda;\frac{-4q}{(1-q)^2}\right).
    \end{align*}
    Therefore, in view of \eqref{eq:S2kerinvFou}, \eqref{eq:S2HarCha}, \eqref{eq:S2Psiasy} and \cite[Lemma~2.1]{CDWY26radial}, to obtain the desired expression, for $0<q\leq \e^{-2}$ we set
    \begin{align}
        b^s(\lambda,q):={}&\left(\frac2{1-q}\right)^{\frac{n-1}2}\left(\lambda^2+\frac{(n-1)^2}4\right)^{-\frac s2} \bc(-\lambda)^{-1}\sum_{\ell=0}^\infty c_\ell(\lambda)\,q^\ell\label{eq:S2symasy}\\
        ={}&\left(\frac2{1-q}\right)^{\frac{n-1}2}\left(\lambda^2+\frac{(n-1)^2}4\right)^{-\frac s2} \bc(-\lambda)^{-1}(1-q)^{\i\lambda}\notag\\
        {}&\qquad\times F\!\left(\frac{n-1}4-\i\frac\lambda2,\frac{3-n}4-\i\frac\lambda2;1-\i\lambda;\frac{-4q}{(1-q)^2}\right).\notag
    \end{align}

    To show that $b^s(\cdot,q)$ is holomorphic in $\{\lambda\in\bC:|\Imaginary\lambda|<(n-1)/2\}$, we first note that the term $(\lambda^2+(n-1)^2/4)^{-s/2}$ is holomorphic there. In addition, we write
    \begin{align*}
        {}&\bc(-\lambda)^{-1}F\!\left(\frac{n-1}4-\i\frac\lambda2,\frac{3-n}4-\i\frac\lambda2;1-\i\lambda;z\right)\\
        ={}&C_n\frac{\Gamma(\frac{n-1}2-\i\lambda)}{\Gamma(-\i\lambda)}\sum_{m=0}^\infty\frac{(\frac{n-1}4-\i\frac\lambda2)_m(\frac{3-n}4-\i\frac\lambda2)_m}{m!}\frac{\Gamma(1-\i\lambda)}{\Gamma(m+1-\i\lambda)}z^m\\
        ={}&C_n\,(-\i\lambda)\sum_{m=0}^\infty\frac{(\frac{n-1}4-\i\frac\lambda2)_m(\frac{3-n}4-\i\frac\lambda2)_m}{m!}\frac{\Gamma(\frac{n-1}2-\i\lambda)}{\Gamma(m+1-\i\lambda)}z^m,
    \end{align*}
    which is also holomorphic in $\{\lambda\in\bC:|\Imaginary\lambda|<(n-1)/2\}$. If additionally $|z|=(\sinh r)^{-2}\leq (\sinh 1)^{-2}<1$, $|\Real\lambda|$ is bounded and $|\Imaginary\lambda|\leq\vartheta$, then all the derivatives of $b^s$ are bounded.

    Finally, the symbol estimates for large $|\Real\lambda|$ hold according to \cite[Lemma~2.1]{APV12wave}, \eqref{eq:S2clsymest} and \eqref{eq:S2symasy}.
\end{proof}

Using this expression, one can make the following decomposition.
\begin{proposition}\label{prop:S2kerdec}
    Let $t\geq 10$. Suppose $\chi_0\in C^\infty_c(\bR)$ such that $\chi_0\equiv 1$ on $[-1/10,1/10]$ and that $\supp \chi_0\subset [-1/5,1/5]$. Then
    \begin{align*}
        K^s_t(r)=C_n\,\chi_0(r-t)\,\e^{-\frac{n-1}2r}\int_{\bR}\e^{\i\lambda(r-t)}b^s(\lambda,\e^{-2r})\,\d \lambda+E^s_t(r),
    \end{align*}
    where for every $2<p<\infty$ and every $s\in\bR$,
    \begin{align*}
        \|f*E^s_t\|_{L^p(\bH^n)}\lesssim \e^{\alpha(p,n)t}\|f\|_{L^p(\bH^n)}.
    \end{align*}
\end{proposition}
\begin{proof}
    We first claim that for every $\alpha(p,n)<\vartheta<(n-1)/2$,
    \begin{align}\label{eq:S2errest}
        |E^s_t(r)|\lesssim_\vartheta
        \begin{cases}
            \e^{-\frac{n-1}2r}\big(\e^{-\vartheta|r-t|}+\e^{-\vartheta(r+t)}\big), & r\geq 1,\\
            \e^{-\vartheta t}, & 0\leq r\leq 1.
        \end{cases}
    \end{align}
    Indeed, for $r\geq 1$, in view of Lemma~\ref{lem:S2kerexp}, we can write
    \begin{align*}
        E^s_t(r)={}&C_n\e^{-\frac{n-1}2r}\left[(1-\chi_0(r-t))\int_{\bR}\e^{\i\lambda(r-t)}b^s(\lambda,\e^{-2r})\,\d \lambda\right.\\
        {}&\qquad\qquad\quad\left.+\int_{\bR}\e^{\i\lambda(r+t)}b^s(\lambda,\e^{-2r})\,\d \lambda\right].
    \end{align*}
    It follows from the Paley--Wiener theorem and integration by parts that $E^s_t$ satisfies the desired estimate \eqref{eq:S2errest} for $r\geq 1$.

    For $0<r\leq 1$, the cutoff vanishes, so it follows from \eqref{eq:S2sphdef} and \eqref{eq:S2kerinvFou} that
    \begin{align*}
        E^s_t(r)=K^s_t(r)=C_n\int_{-r}^r\left(\int_{\bR}\e^{\i\lambda\tau}\cos(t\lambda)\,m^s(\lambda)\,\d\lambda\right)\d \mu_r(\tau).
    \end{align*}
    Here $\d\mu_r$ is a positive measure of total variation $\varphi_0(r)\lesssim 1$, with $\d\mu_0$ being the Dirac mass $\delta_0$ at $0$. Note that $|t\pm \tau|\geq t-1$. Since the multiplier $m^s$ is holomorphic in $\{\lambda\in\bC:|\Imaginary\lambda|<(n-1)/2\}$ and satisfies the symbol estimate of order $-s+n-1$ uniformly in the strip $\{\lambda\in\bC:|\Imaginary\lambda|<\vartheta\}$, by the Paley--Wiener theorem and integration by parts again we obtain the desired estimate \eqref{eq:S2errest} for $E^s_t$ for $0<r\leq 1$. Thus the claimed estimate \eqref{eq:S2errest} is verified.

    Finally, it remains to combine \eqref{eq:S2errest} and the Kunze--Stein inequality (the dual form of \cite[Lemma~3.3]{WZ26lacunary}) to obtain the desired $L^p$-estimates for $E^s_t$ when $2<p<\infty$.
\end{proof}

Let $\{\beta_j\}_{j=0}^\infty$ be an inhomogeneous dyadic partition of unity, that is, a family of even $C^\infty_c(\bR)$ functions satisfying $\supp\beta_0\subset[-2,2]$ and $\beta_j=\beta(2^{-j}|\cdot|)$ for $j\in\bZ_+$ and some $\beta\in C^\infty_c([1/2,2])$ such that
\begin{align*}
    \sum_{j=0}^\infty \beta_j\equiv 1\qquad \text{on }\bR.
\end{align*}
We define the dyadic kernel
\begin{align}\label{eq:S2kerdya}
    K^s_{t,j}(r):=\chi_0(r-t)\,\e^{-\frac{n-1}2r}\int_{\bR}\e^{\i\lambda(r-t)}b^s_j(\lambda,\e^{-2r})\,\d \lambda,
\end{align}
where $b^s_j=b^s\beta_j$. The low frequency term $K^s_{t,0}$ can be estimated directly.
\begin{lemma}\label{lem:S2lowfre}
    For every $t\geq 10$, every $2<p<\infty$ and every $s\in\bR$,
    \begin{align*}
        \|f*K^s_{t,0}\|_{L^p(\bH^n)}\lesssim \e^{\alpha(p,n)t}\|f\|_{L^p(\bH^n)}.
    \end{align*}
\end{lemma}
\begin{proof}
    It follows directly from Lemma~\ref{lem:S2kerexp} and \eqref{eq:S2kerdya} that
    \begin{align*}
        |K^s_{t,0}(r)|\lesssim \e^{-\frac{n-1}2t}\1_{[t-\frac15,t+\frac15]}(r).
    \end{align*}
    Therefore, the Kunze--Stein inequality (the dual form of \cite[Lemma~3.3]{WZ26lacunary}) yields the desired estimate.
\end{proof}

\section{Local smoothing on bounded time intervals}\label{sec:3}

In this section we deduce the hyperbolic local smoothing estimate on bounded time intervals from its Euclidean counterpart. The key ingredient is the following relation between the solutions to the wave equations on Euclidean and hyperbolic spaces.
\begin{proposition}\label{prop:S3relationship}
    For $(v,X)\in \bH^n=\bR^{n-1}\times \bR_+$ and $t\in\bR_+$, let
    \begin{align}\label{eq:S3wedcor}
        R:=X\sinh t,\qquad Z:=X\cosh t.
    \end{align}
    For $f\in C^\infty_c(\bH^n)$ we put $\widetilde f(w,Y):=Y^{(1-n)/2}f(w,Y)$ on $Y>0$ and extend it by $0$ to $Y\leq 0$, and regard $\widetilde f$ as a function on $\bR^n$. Then
    \begin{align*}
        \cos(tD)(f)(v,X)=X^{\frac{n-1}2}\cos(R\sqrt{-\Delta_{\bR^n}})(\widetilde f)(v,Z).
    \end{align*}
\end{proposition}
\begin{proof}
    Recall that in the upper half space model
    \begin{align*}
        \Delta_{\bH^n}=-D^2-\frac{(n-1)^2}4\Id=X^2(\Delta_v+\partial^2_X)+(2-n)X\partial_X.
    \end{align*}
    It follows from the chain rule that
    \begin{align*}
        \square_{\bR^n}:=\partial_R^2-\Delta_v-\partial_Z^2=X^{-2}\partial_t^2-\partial_X^2-X^{-1}\partial_X-\Delta_v,
    \end{align*}
    whence
    \begin{align*}
        \square_{\bR^n}\widetilde u=X^{\frac{1-n}2-2}(\partial_t^2+D^2)u,
    \end{align*}
    where $\widetilde u(R,v,Z):=X^{(1-n)/2}u(t,v,X)$. In addition, at $R=0$, or equivalently $t=0$, we have $X=Z$ and $\partial_RX=0$. Consequently, if $u$ is the solution to
    \begin{align*}
        (\partial_t^2+D^2)u=0,\qquad u\big|_{t=0}=f,\qquad \partial_tu\big|_{t=0}=0,
    \end{align*}
    then $\widetilde u$ satisfies
    \begin{align*}
        \square_{\bR^n}\widetilde u=0,\qquad \widetilde u\big|_{R=0}=\widetilde f,\qquad\partial_R\widetilde u\big|_{R=0}=0.
    \end{align*}
    Note that the transformed coordinates \eqref{eq:S3wedcor} satisfy $Z>R\geq 0$, and the backward light cone from each point of this region meets $R=0$ only when $Z>0$. By the unit speed propagation property as well as the uniqueness of the solution to the wave equation on $\bR^n$ (cf. \cite[p. 36]{Sog14book}), $\widetilde u$ agrees with the Euclidean solution with initial data $(\widetilde f,0)$ on $Z>R\geq 0$.
\end{proof}

\begin{theorem}\label{thm:S3main}
    Suppose Hypothesis~\ref{hypo:EuLS} holds. Then for $\gamma>0$ and $L>0$, we have
    \begin{align*}
        \left(\int_0^L\|\cos(tD)(f)\|^{p_n}_{L^{p_n}(\bH^n)}\d t\right)^{\frac1{p_n}}\lesssim_{\gamma,L} \|f\|_{W^{p_n}_{\gamma}(\bH^n)}.
    \end{align*}
\end{theorem}
\begin{proof}
    Fix $\varepsilon>0$. We first claim that Hypothesis~\ref{hypo:EuLS} implies
    \begin{align}\label{eq:S3EuCosLS}
        \left(\int_0^L\|\cos(t\sqrt{-\Delta_{\bR^n}})(f)\|^{p_n}_{L^{p_n}(\bR^n)}\d t\right)^{\frac1{p_n}}\lesssim_{\varepsilon,L} \|f\|_{W^{p_n}_\varepsilon(\bR^n)}.
    \end{align}
    Indeed, since
    \begin{align*}
        \e^{-\i t\sqrt{-\Delta_{\bR^n}}}(f)=\overline{\e^{\i t\sqrt{-\Delta_{\bR^n}}}(\overline{f})},
    \end{align*}
    it follows from Hypothesis~\ref{hypo:EuLS} that
    \begin{align*}
        \left(\int_1^2\|\e^{-\i t\sqrt{-\Delta_{\bR^n}}}(f)\|^{p_n}_{L^{p_n}(\bR^n)}\d t\right)^{\frac1{p_n}}\lesssim_\varepsilon \|f\|_{W^{p_n}_\varepsilon(\bR^n)},
    \end{align*}
    which in turn implies
    \begin{align*}
            \left(\int_1^2\|\cos(t\sqrt{-\Delta_{\bR^n}})(f)\|^{p_n}_{L^{p_n}(\bR^n)}\d t\right)^{\frac1{p_n}}\lesssim_\varepsilon \|f\|_{W^{p_n}_\varepsilon(\bR^n)}.
    \end{align*}
    By scaling and the H\"ormander--Mikhlin multiplier theorem (cf. \cite[Theorem~6.2.7]{Gra14GTM249}), we obtain that
    \begin{align*}
        \int_{2^\ell}^{2^{\ell+1}}\|\cos(t\sqrt{-\Delta_{\bR^n}})(f)\|^{p_n}_{L^{p_n}(\bR^n)}\d t\lesssim_\varepsilon 2^\ell(1+2^\ell)^{\varepsilon p_n}\|f\|^{p_n}_{W^{p_n}_\varepsilon(\bR^n)}.
    \end{align*}
    Summing over $\ell\leq \lceil\log_2L\rceil$ yields \eqref{eq:S3EuCosLS}.
    
    We then choose the points $\{z_\nu\}_{\nu}\subset \bH^n$ such that the geodesic balls $B(z_\nu,1/2)$ are mutually disjoint, and that $\bigcup_\nu B(z_\nu,1)=\bH^n$. Define the map $\Phi_\nu(x):=z_\nu\cdot x$. We also take a nonnegative cutoff $\chi\in C^\infty_c(\bH^n)$ with $\chi\equiv 1$ on $B(\0,L+1)$ and $\supp\chi\subset B(\0,L+3/2)$. Set $\chi_\nu:=\chi\circ\Phi_\nu^{-1}$. The unit speed propagation property (cf. \cite[pp. 12--13]{Sog14book}) yields that for $x\in B(z_\nu,1)$ and $t\in[0,L]$, one has
    \begin{align}\label{eq:S3USP}
        \cos(tD)(f)(x)=\cos(tD)(f\chi_\nu)(x).
    \end{align}

    Now we set $\widetilde f_\nu(w,Y):=Y^{(1-n)/2}[(f\chi_\nu)\circ\Phi_\nu](w,Y)$. Note that the Riemannian measure $\d V$ is a left Haar measure and the spectral multipliers $m(D)$ commute with left translation. Moreover, in view of Proposition~\ref{prop:S3relationship}, for $x=(v,X)\in B(\0,1)$ and $t\in [0,L]$, we have $X\in(\e^{-1},\e)$, $R:=X\sinh t\in [0,\e\sinh L]$, and
    \begin{align}
        {}&|\cos(tD)[(f\chi_\nu)\circ\Phi_\nu](x)|^{p_n}\d V(x)\d t\label{eq:S3integrand}\\
        ={}&X^{\frac{n-1}2{p_n}-n-1}|\cos(R\sqrt{-\Delta_{\bR^n}})(\widetilde f_\nu)(v,Z)|^{p_n}\d v\d Z\d R\notag\\
        \lesssim{}&|\cos(R\sqrt{-\Delta_{\bR^n}})(\widetilde f_\nu)(v,Z)|^{p_n}\d v\d Z\d R.\notag
    \end{align}
    It therefore follows from \eqref{eq:S3USP}, \eqref{eq:S3integrand} and \eqref{eq:S3EuCosLS} that
    \begin{align*}
        \int_0^L\|\cos(tD)(f)\|^{p_n}_{L^{p_n}(B(z_\nu,1))}\d t&=\int_0^L\|\cos(tD)(f\chi_\nu)\|^{p_n}_{L^{p_n}(B(z_\nu,1))}\d t\\
        &=\int_0^L\|\cos(tD)[(f\chi_\nu)\circ\Phi_\nu]\|^{p_n}_{L^{p_n}(B(\0,1))}\d t\\
        &\lesssim \int_0^{\e\sinh L}\|\cos(R\sqrt{-\Delta_{\bR^n}})(\widetilde f_\nu)\|^{p_n}_{L^{p_n}(\bR^n)}\d R\\
        &\lesssim_{\gamma,L}\|\widetilde f_\nu\|^{p_n}_{W^{p_n}_\gamma(\bR^n)}\lesssim_{\gamma,L}\|(f\chi_\nu)\circ\Phi_\nu\|^{p_n}_{W^{p_n}_\gamma(\bR^n)},
    \end{align*}
    where the last inequality follows from the fact that the term $Y^{(1-n)/2}$ has bounded derivatives on $\supp (\chi_\nu\circ \Phi_\nu)\subset B(\0,L+3/2)$. Set $b:=\sum_\mu\chi_\mu$ and $\psi_\nu:=\chi_\nu/b$ such that $\{\psi_\nu\}_\nu$ forms a partition of unity on $\bH^n$. Then
    \begin{align*}
        \int_0^L\|\cos(tD)(f)\|^{p_n}_{L^{p_n}(\bH^n)}\d t&\lesssim\sum_\nu\int_0^L\|\cos(tD)(f)\|^{p_n}_{L^{p_n}(B(z_\nu,1))}\d t\\
        &\lesssim_{\gamma,L}\sum_\nu\|(f\chi_\nu)\circ\Phi_\nu\|^{p_n}_{W^{p_n}_\gamma(\bR^n)}\\
        &=\sum_\nu\|(fb\,\psi_\nu)\circ\Phi_\nu\|^{p_n}_{W^{p_n}_\gamma(\bR^n)}\\
        &\lesssim\|fb\|^{p_n}_{W^{p_n}_\gamma(\bH^n)}\lesssim \|f\|^{p_n}_{W^{p_n}_\gamma(\bH^n)},
    \end{align*}
    where the penultimate inequality follows from the localization of Sobolev norms in the proof of \cite[Proposition~3.1]{APV12wave} and the last inequality follows from the fact that all covariant derivatives of $b$ are bounded on $\bH^n$.
\end{proof}

\section{Local smoothing on unit time intervals for large times}\label{sec:4}

Throughout this section we fix $T\geq 10$ and $t\in[T,T+1]$. We shall focus on the cosine wave propagators $(-\Delta_{\bH^n})^{-s/2}\cos(tD)$ and show the following implication for large times.
\begin{theorem}\label{thm:S4LSmain}
    Suppose Hypothesis~\ref{hypo:EuLS} holds. Then for $\gamma>0$ and $T\geq 10$, we have
    \begin{align*}
        \left(\int_T^{T+1}\|(-\Delta_{\bH^n})^{-\frac \gamma2}\cos(tD)(f)\|^{p_n}_{L^{p_n}(\bH^n)}\d t\right)^{\frac1{p_n}}\lesssim_\gamma\e^{\frac T{p_n}}\|f\|_{L^{p_n}(\bH^n)}.
    \end{align*}
\end{theorem}

Let $x,y\in\bH^n$. Since $d(\cdot,\cdot)$ is invariant under left translations, we split the dyadic kernels $K^s_{t,j}$ ($j\in\bZ_+$) corresponding to $(-\Delta_{\bH^n})^{-s/2}\cos(tD)$ defined by \eqref{eq:S2kerdya} according to the $X$-coordinates of $y^{-1}x$:
\begin{align}\label{eq:S4splitker}
    K^s_{t,j}(d(x,y))=\sum_{k\in\bZ}\underbrace{K^s_{t,j}(d(y^{-1}x,\0))\,\chi(\phi(y^{-1}x)+T-2k)}_{K^s_{t,j,k}(y^{-1}x)},
\end{align}
where $\chi\in C^\infty_c([-2,2])$ so that $\sum_{k\in\bZ}\chi(\cdot-2k)\equiv 1$ on $\bR$, and $\phi(v,X):=-\log X$. The main result of this section reads as follows.
\begin{theorem}\label{thm:S4main}
    Suppose $k\in \bZ$, $s\in\bR$ and $j\in\bZ_+$. Then:
    \begin{asparaenum}[\rm (1)]
        \item\label{thm:S4main(1)} $\displaystyle\|f*K^s_{t,j,k}\|_{L^{p_n}(\bH^n)}\lesssim \e^{\frac T{p_n}}\e^{-\frac2{p_n}k}2^{\left(\frac1{p_n}-s\right)j}\|f\|_{L^{p_n}(\bH^n)}$.
        \item\label{thm:S4main(2)} Assume further that Hypothesis~\ref{hypo:EuLS} holds. Then for all $\varepsilon>0$,
        \begin{align*}
            \left(\int_T^{T+1}\|f*K^s_{t,j,k}\|^{p_n}_{L^{p_n}(\bH^n)}\d t\right)^{\frac1{p_n}}\lesssim_\varepsilon \e^{\frac T{p_n}}2^{(\varepsilon-s)j}\|f\|_{L^{p_n}(\bH^n)}.
        \end{align*}
    \end{asparaenum}
\end{theorem}

We first show that Theorem~\ref{thm:S4main} implies Theorem~\ref{thm:S4LSmain}.
\begin{proof}[Proof of Theorem~\ref{thm:S4LSmain} assuming Theorem~\ref{thm:S4main}]
    For $j\in\bZ_+$ we write \begin{align*}
        \left(\int_T^{T+1}\|f*K^s_{t,j}\|^{p_n}_{L^{p_n}(\bH^n)}\d t\right)^{\frac1{p_n}}&\leq \left(\sum_{k=\lfloor\frac j2\rfloor+1}^{T+2}+\sum_{k=-2}^{\lfloor\frac j2\rfloor}\right)\left(\int_T^{T+1}\|f*K^s_{t,j,k}\|^{p_n}_{L^{p_n}(\bH^n)}\d t\right)^{\frac1{p_n}}\\
        &\lesssim_\varepsilon \e^{\frac T{p_n}}2^{-sj}(1+2^{\varepsilon j}(1+j))\|f\|_{L^{p_n}(\bH^n)}\\
        &\lesssim_\varepsilon\e^{\frac T{p_n}}2^{(2\varepsilon-s)j}\|f\|_{L^{p_n}(\bH^n)},
    \end{align*}
    where in the penultimate inequality we use Theorem~\ref{thm:S4main}. Hence if we take $s=3\varepsilon$, then in view of Proposition~\ref{prop:S2kerdec} and Lemma~\ref{lem:S2lowfre},
    \begin{align*}
        &\left(\int_T^{T+1}\|(-\Delta_{\bH^n})^{-\frac{3\varepsilon}2}\cos(tD)(f)\|^{p_n}_{L^{p_n}(\bH^n)}\d t\right)^{\frac1{p_n}}\\
        &\qquad\lesssim \left(\int_T^{T+1}\|f*E^s_t\|^{p_n}_{L^{p_n}(\bH^n)}\d t\right)^{\frac1{p_n}}+\sum_{j=0}^\infty\left(\int_T^{T+1}\|f*K^s_{t,j}\|^{p_n}_{L^{p_n}(\bH^n)}\d t\right)^{\frac1{p_n}}\\
        &\qquad\lesssim_\varepsilon\e^{\frac T{p_n}}\|f\|_{L^{p_n}(\bH^n)}.
    \end{align*}
    Taking $\gamma=3\varepsilon$ proves Theorem~\ref{thm:S4LSmain}.
\end{proof}

The rest of this section is devoted to showing Theorem~\ref{thm:S4main}. To this end, we reduce Theorem~\ref{thm:S4main} to natural localized estimates (see Proposition~\ref{prop:S4localized} below) by making use of the following support properties of the kernels $K^s_{t,j,k}$.
\begin{lemma}\label{lem:S4kernelsuppppt}
    Suppose $k\in\bZ$. Then $K^s_{t,j,k}\not\equiv 0$ only if
    \begin{align}\label{eq:S4kkernotzero}
        -\frac85\leq k\leq T+\frac85.
    \end{align}

    In addition, for such $k$, if $y^{-1}x\in\supp K^s_{t,j,k}$, then for $x':=x\cdot(0,\e^k)$ and $y':=y\cdot(0,\e^{T-k})$,
    \begin{align*}
        (x')^{-1}y'\in U:=\big\{(w,Y)\in\bH^n:|w|\leq \sqrt2\e^{\frac85},\,\e^{-2}\leq Y\leq \e^2\big\},
    \end{align*}
    which is independent of $k$.
\end{lemma}
\begin{proof}
    To see the first assertion, we note that $K^s_{t,j,k}(y^{-1}x)\ne 0$ implies
    \begin{align*}
        -T+2k-2\leq \phi(y^{-1}x)\leq -T+2k+2,\qquad T-\frac15\leq d(x,y)\leq T+\frac65.
    \end{align*}
    Since $|\phi(y^{-1}x)|\leq d(x,y)$, this in turn implies \eqref{eq:S4kkernotzero}.

    For the second assertion, we let $(w,Y):=x^{-1}y$. Then $y^{-1}x\in\supp K^s_{t,j,k}$ indicates that
    \begin{align*}
        -T+2k-2\leq -\phi(x^{-1}y)\leq -T+2k+2,\qquad d(x^{-1}y,\0)\leq T+\frac65,
    \end{align*}
    i.e.,
    \begin{align*}
        \e^{-T+2k-2}\leq Y\leq \e^{-T+2k+2},
    \end{align*}
    \begin{align*}
        |w|^2=2Y\cosh d(x,y)-Y^2-1\leq 2Y\e^{d(x,y)}\leq 2\e^{2k+\frac{16}5}.
    \end{align*}
    Then $(x')^{-1}y'=(\e^{-k}w,\e^{T-2k}Y)\in U$.
\end{proof}

We set $\cU:=\{(v,X)\in\bH^n:|v|<1/4,\, \e^{-1/4}<X<\e^{1/4}\}$ and $\cV:=\{(w,Y)\in\bH^n:|w|\leq 1+\sqrt 2\e^{13/5},\, \e^{-3}<Y<\e^3\}$. The group law indicates that $\overline\cU U\subset \cV$. Now we fix a cover $\{z_\nu\cU\}_\nu$ of $\bH^n$ such that both $\{z_\nu\cU\}_\nu$ and $\{z_\nu\cV\}_\nu$ have finite overlap. According to Lemma~\ref{lem:S4kernelsuppppt}, if $y^{-1}x\in\supp K^s_{t,j,k}$ and $x'\in z_\nu\cU$, then $(x')^{-1}y'=((y')^{-1}x')^{-1}\in U$ and
\begin{align*}
    y'=x'(x')^{-1}y'\in z_\nu\cU U\subset z_\nu\cV.
\end{align*}

We choose $\pi_\nu\in C^\infty_c(\bH^n)$ with $\supp \pi_\nu\subset z_\nu\cU$ such that $\sum_\nu\pi_\nu\equiv 1$. We also choose $\eta_\nu\in C^\infty_c(\bH^n)$ such that $\eta_\nu\equiv 1$ on $z_\nu\overline\cU U$ and $\supp \eta_\nu\subset z_\nu\cV$, and assume further that the functions
\begin{align*}
    \pi^0_\nu(v,X):=\pi_\nu(z_\nu\cdot (v,X)),\qquad \eta^0_\nu(w,Y):=\eta_\nu(z_\nu\cdot (w,Y))
\end{align*}
have bounded derivatives with respect to $v,X,w,Y$, uniformly in $\nu$. We then extend $\pi^0_\nu$ to $X\leq 0$ and $\eta^0_\nu$ to $Y\leq 0$ by $0$.

In the sequel we write
\begin{align*}
    (v,X)=x':=x\cdot(0,\e^k),\qquad (w,Y)=y':=y\cdot(0,\e^{T-k}).
\end{align*}
Then
\begin{align*}
    \|f\|^p_{L^p(\bH^n)}=\e^{(n-1)k}\|f((\cdot)\cdot(0,\e^{-k}))\|^p_{L^p(\bH^n)},\qquad \d V(y)=\e^{(n-1)(T-k)}\d V(y'),
\end{align*}
\begin{align*}
    \|f((\cdot)\cdot(0,\e^{k-T}))\|^p_{L^p(\bH^n)}=\e^{(n-1)(k-T)}\|f\|^p_{L^p(\bH^n)}.
\end{align*}

Set
\begin{align}
    K^{s,\nu}_{T,t,j,k}(x',y'):={}&\pi^0_\nu(x')\,\eta^0_\nu(y')\,K^s_{t,j,k}((0,\e^{T-k})\cdot(y')^{-1}x'\cdot(0,\e^{-k}))\label{eq:S4deflocker}\\
    ={}&\chi_0(r-t)\,\e^{-\frac{n-1}2r}\pi^0_\nu(x')\,\eta^0_\nu(y')\,\chi(\phi((y')^{-1}x'))\notag\\
    {}&\qquad\quad\times\int_{\bR}\e^{\i\lambda(r-t)}b^s_j(\lambda,\e^{-2r})\,\d\lambda,\notag
\end{align}
where $r:=d(x'\cdot (0,\e^{-k}),y'\cdot (0,\e^{k-T}))$. We claim that Theorem~\ref{thm:S4main} can be reduced to the following localized estimates.
\begin{proposition}\label{prop:S4localized}
    Suppose $k\in \bZ$, $s\in\bR$ and $j\in\bZ_+$. Let
    \begin{align}\label{eq:S4Tdef}
        \cT^{s,\nu}_{T,t,j,k}(f)(x'):=\int_{\bH^n}f(y')\,K^{s,\nu}_{T,t,j,k}(x',y')\,\d V(y').
    \end{align}
    Then:
    \begin{asparaenum}[\rm (1)]
        \item\label{prop:S4localized(1)} $\displaystyle\|\cT^{s,\nu}_{T,t,j,k}(f)\|_{L^{p_n}(\bH^n)}\lesssim \e^{-\frac{n-1}2T}2^{\left(\frac1{p_n}-s\right)j}\|f\|_{L^{p_n}(\bH^n)}$.
        \item \label{prop:S4localized(2)}Assume further that Hypothesis~\ref{hypo:EuLS} holds. Then for all $\varepsilon>0$,
        \begin{align*}
            \left(\int_T^{T+1}\|\cT^{s,\nu}_{T,t,j,k}(f)\|^{p_n}_{L^{p_n}(\bH^n)}\d t\right)^{\frac1{p_n}}\lesssim_\varepsilon \e^{-\frac{n-1}2T}\e^{\frac2{p_n}k}2^{(\varepsilon-s)j}\|f\|_{L^{p_n}(\bH^n)}.
        \end{align*}
    \end{asparaenum}
\end{proposition}
\begin{proof}[Proof of Theorem~\ref{thm:S4main} assuming Proposition~\ref{prop:S4localized}]
    Here we only show that Proposition~\ref{prop:S4localized}\eqref{prop:S4localized(1)} implies Theorem~\ref{thm:S4main}\eqref{thm:S4main(1)}. For Theorem~\ref{thm:S4main}\eqref{thm:S4main(2)}, use Proposition~\ref{prop:S4localized}\eqref{prop:S4localized(2)} and argue verbatim.

    We write
    \begin{align*}
        &\|f*K^s_{t,j,k}\|^p_{L^p(\bH^n)}\\
        &\qquad=\left\|\int_{\bH^n}f(y)\,K^s_{t,j,k}(y^{-1}\cdot(\cdot))\,\d V(y)\right\|^p_{L^p(\bH^n)}\\
        &\qquad=\e^{(n-1)k}\left\|\e^{(n-1)(T-k)}\int_{\bH^n}f(y'\cdot(0,\e^{k-T}))\right.\\
        &\qquad\qquad\qquad\left.\vphantom{\int_{\bH^n}}\times K^s_{t,j,k}((0,\e^{T-k})\cdot(y')^{-1}\cdot(\cdot)\cdot(0,\e^{-k}))\,\d V(y')\right\|^p_{L^p(\bH^n)}\\
        &\qquad\lesssim\e^{(n-1)k}\e^{(n-1)(T-k)p}\sum_\nu\left\|\int_{\bH^n}f(y'\cdot(0,\e^{k-T}))\,\pi_\nu(\cdot)\,\eta_\nu(y')\right.\\
        &\qquad\qquad\qquad\left.\vphantom{\int_{\bH^n}}\times K^s_{t,j,k}((0,\e^{T-k})\cdot(y')^{-1}\cdot(\cdot)\cdot(0,\e^{-k}))\,\d V(y')\right\|^p_{L^p(\bH^n)}\\
        &\qquad=\e^{(n-1)k+(n-1)(T-k)p}\sum_\nu\left\|\int_{\bH^n}f(z_\nu y'\cdot(0,\e^{k-T}))\,K^{s,\nu}_{T,t,j,k}(\cdot,y')\,\d V(y')\right\|^p_{L^p(\bH^n)},
    \end{align*}
    where the penultimate inequality follows from the finite overlap property of $\{z_\nu\cU\}_\nu$ and Lemma~\ref{lem:S4kernelsuppppt} as well as H\"older's inequality, while the last equality follows from the fact that the Riemannian measure is invariant under left translation. Meanwhile, it follows from Proposition~\ref{prop:S4localized}\eqref{prop:S4localized(1)} that
    \begin{align*}
        &\sum_\nu\left\|\int_{\bH^n}f(z_\nu y'\cdot(0,\e^{k-T}))\,K^{s,\nu}_{T,t,j,k}(\cdot,y')\,\d V(y')\right\|^{p_n}_{L^{p_n}(\bH^n)}\\
        &\qquad\lesssim\e^{-\frac{n-1}2p_nT}2^{p_n\left(\frac1{p_n}-s\right)j}\sum_\nu\|f(z_\nu\cdot(\cdot)\cdot(0,\e^{k-T}))\,\1_{\cV}\|^{p_n}_{L^{p_n}(\bH^n)}\\
        &\qquad\lesssim\e^{-\frac{n-1}2p_nT}2^{p_n\left(\frac1{p_n}-s\right)j}\e^{(n-1)(k-T)}\|f\|^{p_n}_{L^{p_n}(\bH^n)},
    \end{align*}
    where the last inequality follows from the left invariance of the Riemannian measure as well as the finite overlap property of $\{z_\nu\cV\}_\nu$. Theorem~\ref{thm:S4main}\eqref{thm:S4main(1)} is therefore proved. 
\end{proof}

In Subsection~\ref{subsec:SS4.1}, we express $\cT^{s,\nu}_{T,t,j,k}$ in terms of oscillatory integral operators with a quadratic phase and use this representation to prove Proposition~\ref{prop:S4localized}\eqref{prop:S4localized(1)}. In Subsection~\ref{subsec:SS4.2}, we establish local smoothing estimates for these operators by assuming Hypothesis~\ref{hypo:EuLS} and use them to prove Proposition~\ref{prop:S4localized}\eqref{prop:S4localized(2)}.

\subsection{Oscillatory integral representation of \texorpdfstring{$K^{s,\nu}_{T,t,j,k}$}{Ks,νT,t,j,k}}\label{subsec:SS4.1}

We fix a $k$ satisfying \eqref{eq:S4kkernotzero} and set $\kappa:=\e^{k-T}$. In the following coordinates, the kernel $K^{s,\nu}_{T,t,j,k}$ has an oscillatory integral representation with a quadratic phase \eqref{eq:S4Fkphase} below. Let $x'=(v,X)$, $y'=(w,Y)$ such that $(x',y')\in \supp K^{s,\nu}_{T,t,j,k}$. Then it follows from \eqref{eq:S2defgeodis} that
\begin{align*}
    2\e^{-k}\kappa XY\cosh d(x'\cdot (0,\e^{-k}),y'\cdot (0,\e^{k-T}))=\e^{-2k}X^2+\kappa^2Y^2+|v-w|^2.
\end{align*}
In particular, if we set $h:=r-t$,
\begin{align}\label{eq:S4corchange}
    B:=X\e^{T-t-2k},\qquad S:=X\e^{-T}(\e^t-\e^{-t})
\end{align}
and
\begin{align}\label{eq:S4Fkphase}
    F_\kappa(v,B,S,w,Y):=S(B-Y)+\kappa^2(B-Y)^2+|v-w|^2,
\end{align}
we have
\begin{align}\label{eq:S4meachange}
    \d v\d X\d t=\frac{\e^{2k}}{2X}\d v\d B\d S
\end{align}
and
\begin{align}\label{eq:S4distrewrite}
    \e^h+\e^{-2t}\e^{-h}=1+\e^{-2t}+\frac{F_\kappa(v,B,S,w,Y)}{(S+\kappa^2B)Y}.
\end{align}
Additionally, in view of \eqref{eq:S4kkernotzero}, $0<\kappa\leq\e^{8/5}$. Furthermore, if we set
\begin{align}\label{eq:S4Hexp}
    H_\kappa:=\left((S+\kappa^2B)Y\int_0^1(\e^{\tau h}-\e^{-2t}\e^{-\tau h})\,\d \tau\right)^{-1},
\end{align}
then \eqref{eq:S4distrewrite} can be rewritten as
\begin{align}\label{eq:S4relaHhF}
    h=H_\kappa F_\kappa.
\end{align}

Substituting \eqref{eq:S4relaHhF} and setting $\theta=\lambda H_\kappa$ in \eqref{eq:S4deflocker}, we have
\begin{align}
    K^{s,\nu}_{T,t,j,k}(x',y')&=\e^{-\frac{n-1}2t}\tchi_0(h)\,\pi^0_\nu(v,X)\,\eta^0_\nu(w,Y)\,\chi\!\left(\log\frac YX\right)\label{eq:S4kerrewrite}\\
    &\qquad\quad\times\int_{\bR}\frac{\e^{\i\theta F_\kappa(v,B,S,w,Y)}}{H_\kappa(v,B,S,w,Y)}\,b^s_j\!\left(\frac\theta{H_\kappa(v,B,S,w,Y)},\e^{-2(h+t)}\right)\d\theta,\notag
\end{align}
where $\tchi_0(h)=\e^{-\frac{n-1}2h}\chi_0(h)$.

We choose a fixed cutoff $\psi\in C^\infty_c(\bR^{n-1}\times\bR\times\bR_+)$ equal to $1$ on the images under \eqref{eq:S4corchange} of $(v,X)\in\cU$ and $T\leq t\leq T+1$. By \eqref{eq:S4kkernotzero} and \eqref{eq:S4corchange}, these images satisfy $|v|,B\lesssim 1$ and $S\sim 1$, so we may take $\supp\psi\subset\{|v|,|B|\lesssim 1,\ S\sim 1\}$. Let $\omega\in C^\infty_c((-1/50,1/50))$ be equal to $1$ on $[-1/100,1/100]$, and set
\begin{align*}
    \psi_\kappa(v,B,S):=\psi(v,B,S)\,\omega\!\left(\frac{\kappa^2B}{S}\right).
\end{align*}
On these images $\kappa^2B/S=(\e^{2t}-1)^{-1}<1/100$ since $t\geq 10$, so $\psi_\kappa=1$ there.

For $B>0$, we define the amplitude
\begin{align}
    a^{s,\nu}_{j,\kappa}(\theta,v,B,S,w,Y)&:=\psi_\kappa(v,B,S)\,\eta^0_\nu(w,Y)\,\chi_0(h)\,Y^{-n}\,\e^{-\frac{n-1}2h}H_\kappa^{-1}\label{eq:S4asymdef}\\
    &\qquad\quad\times b^s_j\!\left(\frac{\theta}{H_\kappa},\e^{-2(h+t)}\right).\notag
\end{align}
To prove uniform symbol estimates for $a^{s,\nu}_{j,\kappa}$, we need the following result concerning derivative estimates for the function $H_\kappa$.
\begin{lemma}\label{lem:S4Hbddderi}
    On $\supp(\psi_\kappa(v,B,S)\,\eta^0_\nu(w,Y)\,\chi_0(h))$ with $B>0$, the function $H_\kappa$ satisfies
    \begin{align*}
        |H_\kappa|\sim 1,\qquad |\partial^\alpha_{v,B,S,w,Y}H_\kappa(v,B,S,w,Y)|\leq C_\alpha
    \end{align*}
    for every multi-index $\alpha$.
\end{lemma}
\begin{proof}
    In view of \eqref{eq:S4corchange},
    \begin{align}\label{eq:S4corrange}
        |h|\leq1/5,\qquad |v|,B,|w|\lesssim 1,\qquad S,Y\sim 1,\qquad \e^{-2t}=\frac{\kappa^2B}{S+\kappa^2B}\leq\frac1{51},
    \end{align}
    which implies
    \begin{align}\label{eq:S4defHdenoest}
        (S+\kappa^2B)Y\int_0^1(\e^{\tau h}-\e^{-2t}\e^{-\tau h})\,\d \tau\sim 1.
    \end{align}
    Then it follows from \eqref{eq:S4Hexp} that $|H_\kappa|\sim 1$.

    We now show that all the derivatives of $H_\kappa$ satisfy the desired uniform estimates. We first claim that all the derivatives of $h$ are uniformly bounded. Indeed, note that in view of \eqref{eq:S4distrewrite}, if $|\alpha|=1$,
    \begin{align*}
        (\e^h-\e^{-2t}\e^{-h})\,\partial^\alpha_{v,B,S,w,Y}h=(1-\e^{-h})\,\partial^\alpha_{v,B,S,w,Y}(\e^{-2t})+\partial^\alpha_{v,B,S,w,Y}\!\left(\frac{F_\kappa(v,B,S,w,Y)}{(S+\kappa^2B)Y}\right).
    \end{align*}
    Since $|h|\leq 1/5$ and $\e^{-2t}\leq 1/51$, $\e^h-\e^{-2t}\e^{-h}\sim 1$. In addition, since $B,\kappa\lesssim 1$, and $S+\kappa^2B\gtrsim 1$, by \eqref{eq:S4corrange} all the derivatives of $\e^{-2t}$ are uniformly bounded. It follows that all the first-order derivatives of $h$ are bounded. The uniform estimates for the higher-order derivatives of $h$ can be derived using induction, so the claim is proved.
    
    Finally, \eqref{eq:S4Hexp} and \eqref{eq:S4defHdenoest} yield the desired uniform estimates for all the derivatives of $H_\kappa$.
\end{proof}

We now express $\cT^{s,\nu}_{T,t,j,k}$ in terms of oscillatory integral operators with phase $F_\kappa$. We then prove Proposition~\ref{prop:S4localized}\eqref{prop:S4localized(1)} by verifying the local canonical graph condition at fixed $t$. We denote by
\begin{align*}
    \widehat f(\xi)=\int_{\bR^n}\e^{-\i x\cdot\xi}f(x)\,\d x\quad\text{and}\quad f(x)=\frac1{(2\uppi)^n}\int_{\bR^n}\e^{\i x\cdot\xi}\widehat f(\xi)\,\d \xi
\end{align*}
the Fourier transform of $f$ on $\bR^n$ and its Fourier inversion.

\begin{proposition}\label{prop:S4rewrite}
    Let $\cT^{s,\nu}_{T,t,j,k}$ be the operators in \eqref{eq:S4Tdef}. Then under the coordinates given by \eqref{eq:S4corchange},
    \begin{align}\label{eq:S4TexpofR}
        \cT^{s,\nu}_{T,t,j,k}(f)(v,X)=\e^{-\frac{n-1}2T}\int_{\bR}\widehat\chi(\rho)\, M_{\nu,\rho}(v,X,t-T)\,\cR^{s,\nu}_{j,\kappa}(\widetilde f_\rho)(v,B,S)\,\d\rho,
    \end{align}
    where $\widetilde f_\rho(w,Y)=\1_{\cV}(w,Y)\,Y^{\i\rho}f(w,Y)$,
    \begin{align*}
        M_{\nu,\rho}(v,X,\tau)=\frac1{2\uppi}\e^{-\frac{n-1}2\tau}\pi^0_\nu(v,X)\,X^{-\i\rho}\1_{[0,1]}(\tau),
    \end{align*}
    and
    \begin{align}\label{eq:S4Rexp}
        \cR^{s,\nu}_{j,\kappa}(g)(v,B,S)=\int_{\bR^n}\int_{\bR}\e^{\i\theta F_\kappa(v,B,S,w,Y)}a^{s,\nu}_{j,\kappa}(\theta,v,B,S,w,Y)\, g(w,Y)\,\d\theta\d w\d Y
    \end{align}
    with $a^{s,\nu}_{j,\kappa}$ as in \eqref{eq:S4asymdef}.
    
    In addition, the amplitude $a^{s,\nu}_{j,\kappa}$ admits a $C^\infty$-extension to all $B\in\bR$ that satisfies the symbol estimates
    \begin{align}\label{eq:S4asymest}
        |\partial^\ell_\theta\partial^\alpha_{v,B,S,w,Y}a^{s,\nu}_{j,\kappa}(\theta,v,B,S,w,Y)|\lesssim_{\alpha,\ell}2^{\left(\frac{n-1}2-s-\ell\right)j}\1_{[C^{-1}2^j,C2^j]}(|\theta|)
    \end{align}
    for every multi-index $\alpha$ and every $\ell\in\bZ_{\geq 0}$, uniformly in $j,\kappa,\nu$.
\end{proposition}
\begin{proof}
    Note that by the Fourier inversion formula, we have
    \begin{align*}
        \chi\!\left(\log\frac YX\right)=\frac1{2\uppi}\int_{\bR}\widehat\chi(\rho)\,Y^{\i\rho}X^{-\i\rho}\d \rho.
    \end{align*}
    Combining this with \eqref{eq:S4kerrewrite} yields the expression \eqref{eq:S4TexpofR}. The symbol estimates \eqref{eq:S4asymest} for $B>0$ follow from the chain rule and Lemmas~\ref{lem:S2kerexp} and~\ref{lem:S4Hbddderi}. These estimates give one-sided limits at $B=0$ for all mixed derivatives of $a^{s,\nu}_{j,\kappa}$. We fix a Seeley extension operator in the $B$-variable, which commutes with differentiation in $(\theta,v,S,w,Y)$ and extends $a^{s,\nu}_{j,\kappa}$ smoothly to $B<0$. The extended amplitude (still denoted by $a^{s,\nu}_{j,\kappa}$) is supported in $|\theta|\sim 2^j$ and satisfies \eqref{eq:S4asymest}.
\end{proof}

\begin{proof}[Proof of Proposition~\ref{prop:S4localized}\eqref{prop:S4localized(1)}]
    In the coordinates \eqref{eq:S4corchange}, set
    \begin{align*}
        \tcR^{s,\nu}_{T,j,\kappa}(f)(t,v,X):=\cR^{s,\nu}_{j,\kappa}(f)(v,B,S)=\cR^{s,\nu}_{j,\kappa}(f)\big(v,X\e^{T-t-2k},X\e^{-T}(\e^t-\e^{-t})\big).
    \end{align*}
    By \eqref{eq:S4TexpofR}, it suffices to prove that for all $T\geq 10$ and $t\in[T,T+1]$,
    \begin{align}\label{eq:S4fixtime}
        \|\tcR^{s,\nu}_{T,j,\kappa}(f)(t,\cdot)\|_{L^{p_n}(\cU)}\lesssim 2^{\left(\frac1{p_n}-s\right)j}\|f\|_{L^{p_n}(\bR^{n-1}\times\bR)}.
    \end{align}

    Indeed, the Schwartz kernel of $\tcR^{s,\nu}_{T,j,\kappa}$ is given by
    \begin{align*}
        \int_{\bR}\e^{\i\phi_{T,t,\kappa}(\theta,v,X,w,Y)}\ta^{s,\nu}_{T,t,j,\kappa}(\theta,v,X,w,Y)\,\d\theta,
    \end{align*}
    where
    \begin{align*}
        \phi_{T,t,\kappa}(\theta,v,X,w,Y)&=\theta F_\kappa(v,bX,cX,w,Y)\\
        &=\theta\,\big(cX(bX-Y)+\kappa^2(bX-Y)^2+|v-w|^2\big),
    \end{align*}
    \begin{align*}
        \ta^{s,\nu}_{T,t,j,\kappa}(\theta,v,X,w,Y)=a^{s,\nu}_{j,\kappa}(\theta,v,bX,cX,w,Y)
    \end{align*}
    with
    \begin{align*}
        b=\e^{T-t-2k}\lesssim 1,\qquad c=\e^{-T}(\e^t-\e^{-t})\sim 1.
    \end{align*}
    Since
    \begin{align*}
        \begin{pmatrix}
            \frac{\partial^2\phi_{T,t,\kappa}}{\partial(v,X)\,\partial(w,Y)} & \frac{\partial^2\phi_{T,t,\kappa}}{\partial(v,X)\,\partial\theta}\\
            \frac{\partial^2\phi_{T,t,\kappa}}{\partial\theta\,\partial(w,Y)} & \frac{\partial^2\phi_{T,t,\kappa}}{\partial\theta^2}
        \end{pmatrix}=\begin{pmatrix}
            -2\theta\Id_{n-1} & 0 & 2(v-w)^\trans\\
            0 & -\theta d & 2X\e^{-2k}-dY\\
            -2(v-w) & -dX+2\kappa^2Y & 0
        \end{pmatrix}
    \end{align*}
    with $d=2\kappa^2b+c$, we have
    \begin{align*}
        \left|\det\begin{pmatrix}
            \frac{\partial^2\phi_{T,t,\kappa}}{\partial(v,X)\,\partial(w,Y)} & \frac{\partial^2\phi_{T,t,\kappa}}{\partial(v,X)\,\partial\theta}\\
            \frac{\partial^2\phi_{T,t,\kappa}}{\partial\theta\,\partial(w,Y)} & \frac{\partial^2\phi_{T,t,\kappa}}{\partial\theta^2}
        \end{pmatrix}\right|=(2|\theta|)^{n-1}c^2XY\sim|\theta|^{n-1}\qquad\text{on }\supp \ta^{s,\nu}_{T,t,j,\kappa}
    \end{align*}
    when $\partial_\theta\phi_{T,t,\kappa}(\theta,v,X,w,Y)=F_\kappa(v,bX,cX,w,Y)=0$, so the phase $\phi_{T,t,\kappa}$ satisfies the local canonical graph condition \cite[(6.2.3)]{Sog17book} uniformly. On the other hand, according to \eqref{eq:S4asymest}, the amplitude $\ta^{s,\nu}_{T,t,j,\kappa}$ satisfies the uniform symbol estimate
    \begin{align*}
        |\partial^\ell_\theta\partial^\alpha_{v,X,w,Y}\ta^{s,\nu}_{T,t,j,\kappa}(\theta,v,X,w,Y)|\lesssim_{\alpha,\ell}2^{\left(\frac{n-1}2-s-\ell\right)j}\sim2^{\left(\frac1{p_n}-s\right)j}(1+|\theta|)^{\frac{n-1}2-\frac1{p_n}-\ell}
    \end{align*}
    on $\supp \ta^{s,\nu}_{T,t,j,\kappa}$. Estimate \eqref{eq:S4fixtime} now follows from \cite[Proposition~6.2.1(2)]{Sog17book}.
\end{proof}

\subsection{Local smoothing estimates for operators with phase \texorpdfstring{$F_\kappa$}{Fκ}}\label{subsec:SS4.2}

The aim of this subsection is to derive local smoothing estimates for the operators given by \eqref{eq:S4Rexp}. More generally, let
\begin{align*}
    F_\kappa(v,B,S,w,Y):=S(B-Y)+\kappa^2(B-Y)^2+|v-w|^2,\qquad 0<\kappa\lesssim 1
\end{align*}
be the phase function in \eqref{eq:S4Fkphase}, and let the amplitude $a^s_{j,\kappa}$ satisfy the uniform symbol estimate
\begin{align*}
    |\partial^\ell_\theta\partial^\alpha_{v,B,S,w,Y}a^s_{j,\kappa}(\theta,v,B,S,w,Y)|\lesssim_{\alpha,\ell}2^{\left(\frac{n-1}2-s-\ell\right)j}\1_{\{\cdot\sim 2^j\}}(|\theta|)
\end{align*}
as in \eqref{eq:S4asymest} and the support condition $\supp a^s_{j,\kappa}(\theta,\cdot)\subset \cZ\times \cY$ with
\begin{align*}
    \cZ:=\{(v,B,S)\in\bR^{n-1}\times\bR\times\bR_+:|v|,|B|\lesssim 1,S\sim 1\},
\end{align*}
\begin{align*}
    \cY:=\{(w,Y)\in\bR^{n-1}\times\bR:|w|,|Y|\lesssim 1\}.
\end{align*}
Define the operator
\begin{align}\label{eq:S4Rdefre}
    \cR^s_{j,\kappa}(f)(v,B,S):=\int_{\bR^n}\int_{\bR}\e^{\i\theta F_\kappa(v,B,S,w,Y)}a^s_{j,\kappa}(\theta,v,B,S,w,Y)\, f(w,Y)\,\d\theta\d w\d Y
\end{align}
analogously to \eqref{eq:S4Rexp}. We shall show that, by assuming the sharp Euclidean local smoothing estimate, the following estimate holds.
\begin{proposition}\label{prop:S4LSOIO}
    Under Hypothesis~\ref{hypo:EuLS}, the operators $\cR^s_{j,\kappa}$ satisfy
    \begin{align*}
        \|\cR^s_{j,\kappa}(f)\|_{L^{p_n}(\cZ)}\lesssim_\varepsilon 2^{(\varepsilon-s)j}\|f\|_{L^{p_n}(\bR^{n-1}\times \bR)}
    \end{align*}
    for every $\varepsilon>0$.
\end{proposition}

To show Proposition~\ref{prop:S4LSOIO}, we use the following result to decompose $\cR^s_{j,\kappa}$ into two Fourier integral operators and a rapidly decreasing remainder.
\begin{lemma}\label{lem:S4RFIO}
    There exist constants $c_1,c_2,c_3,\kappa_0>0$, such that the operator $\cR^s_{j,\kappa}$ can be written as
    \begin{align*}
        \cR^s_{j,\kappa}(f)(v,B,S)&=\sum_{\iota\in\{-1,1\}}\int_{\bR^n}\e^{\i(v,B)\cdot\eta+\i Sq^\iota_\kappa(\eta)}A^{s,\iota}_{j,\kappa}(\eta,v,B,S)\,\hf(\eta)\,\d\eta\\
        &\qquad+\int_{\bR^n}E_{j,\kappa}(v,B,S,w,Y)\,f(w,Y)\,\d w\d Y,
    \end{align*}
    where
    \begin{align*}
        q^\iota_\kappa(\eta)=\frac{\eta_n-\iota\sqrt{\eta_n^2+\kappa^2|\eta'|^2}}{2\kappa^2},
    \end{align*}
    the amplitude $A^{s,\iota}_{j,\kappa}(\eta,v,B,S)$ satisfies the uniform symbol estimates
    \begin{align}\label{eq:S4ampsymest}
        |\partial^\gamma_\eta\partial^\alpha_{v,B,S}A^{s,\iota}_{j,\kappa}(\eta,v,B,S)|\lesssim_{\alpha,\gamma}2^{-(s+|\gamma|)j}
    \end{align}
    with $\supp A^{s,\iota}_{j,\kappa}\subset\Gamma^\iota_{j,\kappa}\times \cZ$ and
    \begin{align}\label{eq:S4defGamma}
        \Gamma^\iota_{j,\kappa}:=\{\eta\in\bR^n:c_12^j\leq |\eta|\leq c_22^j,\text{ additionally }\iota\eta_n\geq c_3|\eta'|\text{ for }\kappa\leq\kappa_0\},
    \end{align}
    and the remainder $E_{j,\kappa}(v,B,S,w,Y)$ satisfies
    \begin{align}\label{eq:S4errkerest}
        |E_{j,\kappa}(v,B,S,w,Y)|\lesssim_{M,N}2^{-Mj}(1+|(w,Y)|)^{-N}\qquad \text{for all }M,N\geq 0
    \end{align}
     and vanishes unless $(v,B,S)\in \cZ$.
\end{lemma}
\begin{proof}
    Since
    \begin{align*}
        f(w,Y)=(2\uppi)^{-n}\int_{\bR^n}\e^{\i(w,Y)\cdot\eta}\hf(\eta)\,\d\eta,
    \end{align*}
    by definition \eqref{eq:S4Rdefre}, we have
    \begin{align*}
        \cR^s_{j,\kappa}(f)(v,B,S)=\int_{\bR^n}b^s_{j,\kappa}(\eta,v,B,S)\,\hf(\eta)\,\d\eta,
    \end{align*}
    where
    \begin{align*}
        b^s_{j,\kappa}(\eta,v,B,S)&=(2\uppi)^{-n}\int_{\bR^n}\int_{\bR}\e^{\i[\theta F_\kappa(v,B,S,w,Y)+(w,Y)\cdot \eta]}a^s_{j,\kappa}(\theta,v,B,S,w,Y)\,\d\theta\d w\d Y\\
        &=2^{\left(\frac{n+1}2-s\right)j}\sum_{\iota\in\{-1,1\}}b^{s,\iota}_{j,\kappa}(\eta,v,B,S),\notag
    \end{align*}
    \begin{align}\label{eq:S4defbiota}
        b^{s,\iota}_{j,\kappa}(\eta,v,B,S)=\int_{\bR^n}\int_0^\infty\e^{\i2^j\Psi^\iota_\kappa(\lambda,w,Y,2^{-j}\eta,v,B,S)}\ta^{s,\iota}_{j,\kappa}(\lambda,w,Y,v,B,S)\,\d\lambda\d w\d Y,
    \end{align}
    with the amplitude
    \begin{align*}
        \ta^{s,\iota}_{j,\kappa}(\lambda,w,Y,v,B,S)=(2\uppi)^{-n}2^{(s-\frac{n-1}2)j}a^s_{j,\kappa}(\iota2^j\lambda,v,B,S,w,Y)
    \end{align*}
    belonging to a uniformly bounded $C^\infty$ family with $\supp \ta^{s,\iota}_{j,\kappa}\subset \{\lambda\in\bR_+:\lambda\sim 1\}\times\cY\times\cZ$,
    \begin{align*}
        \Psi^\iota_\kappa(\lambda,w,Y,\zeta,v,B,S)=\iota\lambda F_\kappa(v,B,S,w,Y)+(w,Y)\cdot\zeta.
    \end{align*}
    
    The critical point $(\lambda_*,w_*,Y_*)$ of the phase function $\Psi^\iota_\kappa(\cdot,\zeta,v,B,S)$ satisfies
    \begin{align*}
        \nabla_{\lambda,w,Y}\Psi^\iota_\kappa(\lambda_*,w_*,Y_*,\zeta,v,B,S)=0,
    \end{align*}
    which is equivalent to
    \begin{align}\label{eq:S4cripteqn}
        \begin{cases}
            F_\kappa(v,B,S,w_*,Y_*)=S(B-Y_*)+\kappa^2(B-Y_*)^2+|v-w_*|^2=0,\\
            2\iota\lambda_*(w_*-v)+\zeta'=0,\\
            \iota\lambda_*(2\kappa^2(Y_*-B)-S)+\zeta_n=0.
        \end{cases}
    \end{align}
    For $\zeta\ne 0$, it follows that
    \begin{align}\label{eq:S4criticalpoint}
        \begin{cases}
            \displaystyle\lambda_*=\frac{Q_\kappa(\zeta)}S,\smallskip\\
            \displaystyle w_*=v-\iota\frac{\zeta'S}{2Q_\kappa(\zeta)},\smallskip\\
            \displaystyle Y_*=B+\frac S{2\kappa^2}\left(1-\iota\frac{\zeta_n}{Q_\kappa(\zeta)}\right),
        \end{cases}
    \end{align}
    where $Q_\kappa(\zeta)=\sqrt{\zeta_n^2+\kappa^2|\zeta'|^2}$. At this critical point
    \begin{align*}
        \Hess_{\lambda,w,Y}\Psi^\iota_\kappa(\lambda_*,w_*,Y_*,\zeta,v,B,S)&=\left.\begin{pmatrix}
            0 & \iota\nabla_{w,Y}F_\kappa\\
            \iota(\nabla_{w,Y}F_\kappa)^\trans & \iota\lambda_*\Hess_{w,Y}F_\kappa
        \end{pmatrix}
        \right|_{(v,B,S,w_*,Y_*)}.
    \end{align*}
    Since
    \begin{align*}
        \det\begin{pmatrix}
            0 & b\\
            b^\trans & A
        \end{pmatrix}
        =-bA^{-1}b^\trans\det A
    \end{align*}
    provided $A$ is invertible, and
    \begin{align*}
        \det\Hess_{w,Y}F_\kappa(v,B,S,w_*,Y_*)=2^n\kappa^2,
    \end{align*}
    \begin{align*}
        \left.\nabla_{w,Y}F_\kappa\,(\Hess_{w,Y}F_\kappa)^{-1}(\nabla_{w,Y}F_\kappa)^\trans\right|_{(v,B,S,w_*,Y_*)}=2|v-w_*|^2+\frac{(S-2\kappa^2(Y_*-B))^2}{2\kappa^2},
    \end{align*}
    it follows from \eqref{eq:S4criticalpoint} and the identity
    \begin{align}\label{eq:S4Fidentity}
        (S-2\kappa^2(Y_*-B))^2+4\kappa^2|v-w_*|^2=S^2+4\kappa^2F_\kappa(v,B,S,w_*,Y_*)=S^2
    \end{align}
    that
    \begin{align}\label{eq:S4detphase}
        |\det\Hess_{\lambda,w,Y}\Psi^\iota_\kappa(\lambda_*,w_*,Y_*,\zeta,v,B,S)|=\frac{S^2}{2\kappa^2\lambda_*}2^n\kappa^2\lambda_*^n=2^{n-1}\lambda_*^{n-1}S^2.
    \end{align}

    Suppose that the critical point $(\lambda_*,w_*,Y_*)$ lies in the support of $\ta^{s,\iota}_{j,\kappa}(\cdot,\cdot,\cdot,v,B,S)$. Since $F_\kappa(v,B,S,w_*,Y_*)=0$, it follows from \eqref{eq:S4Fidentity} and the support conditions that
    \begin{align*}
        1\lesssim \frac{S}{\max\{1,\kappa\}}
        \leq |\nabla_{w,Y}F_\kappa(v,B,S,w_*,Y_*)|\lesssim 1.
    \end{align*}
    The critical point equation \eqref{eq:S4cripteqn} gives
    \begin{align*}
        \zeta=-\iota\lambda_*\nabla_{w,Y}F_\kappa(v,B,S,w_*,Y_*).
    \end{align*}
Since $\lambda_*\sim 1$ on this support, we obtain $|\zeta|\sim 1$. The additional constraint $\iota\zeta_n\gtrsim |\zeta|$ for $\kappa$ sufficiently small follows from
    \begin{align*}
        \iota\zeta_n&=Q_\kappa(\zeta)\left(1-(Y_*-B)\frac{2\kappa^2}S\right)\\
        &=\lambda_*(S-2\kappa^2(Y_*-B))\sim 1\sim|\zeta|
    \end{align*}
    by \eqref{eq:S4criticalpoint}. We may therefore choose the constants $c_1,c_2,c_3$ in \eqref{eq:S4defGamma} so that, for each sign $\iota\in\{-1,1\}$ and each of the two ranges $0<\kappa\leq\kappa_0$ and $\kappa>\kappa_0$, all such frequencies $\zeta$ lie in a fixed compact subset of $\operatorname{int}(2^{-j}\Gamma^\iota_{j,\kappa})$. For each sign and each range, choose a single cutoff $\chi^\iota_\kappa\in C_c^\infty(\mathbb R^n)$ supported in this interior and identically one on a neighborhood of that compact set. For $(\lambda,w,Y,v,B,S)\in\supp\widetilde a_{j,\kappa}^{s,\iota}$ and $\zeta\in\operatorname{supp}(1-\chi_\kappa^\iota)$, we have
    \begin{align}\label{eq:S4nondegphaest}
        |\nabla_{\lambda,w,Y}\Psi^\iota_\kappa(\lambda,w,Y,\zeta,v,B,S)|\gtrsim 1+|\zeta|.
    \end{align}
    
    It follows from \eqref{eq:S4criticalpoint} that
    \begin{align*}
        \Psi^\iota_\kappa(\lambda_*,w_*,Y_*,\zeta,v,B,S)&=w_*\cdot\zeta'+Y_*\zeta_n\\
        &=(v,B)\cdot\zeta+S\frac{\zeta_n-\iota Q_\kappa(\zeta)}{2\kappa^2}\\
        &=(v,B)\cdot\zeta+Sq^\iota_\kappa(\zeta).
    \end{align*}
    Define
    \begin{align*}
        A^{s,\iota}_{j,\kappa}(\eta,v,B,S):=2^{\left(\frac{n+1}2-s\right)j}\chi^\iota_\kappa(2^{-j}\eta)\,\e^{-\i[(v,B)\cdot\eta+Sq^\iota_\kappa(\eta)]}b^{s,\iota}_{j,\kappa}(\eta,v,B,S).
    \end{align*}
    Then the definition of $b^{s,\iota}_{j,\kappa}$ \eqref{eq:S4defbiota} and the stationary phase theorem \cite[Proposition~6 on p. 344]{Ste93book} yield that
    \begin{align*}
        {}&A^{s,\iota}_{j,\kappa}(2^j\zeta,v,B,S)\\
        ={}&(2\uppi)^{\frac{n+1}2}2^{-sj}\e^{\i\uppi\iota\frac{n-1}4}\frac{\chi^\iota_\kappa(\zeta)\,\ta^{s,\iota}_{j,\kappa}(\lambda_*,w_*,Y_*,v,B,S)}{\sqrt{|\det\Hess_{\lambda,w,Y}\Psi^\iota_\kappa(\lambda_*,w_*,Y_*,\zeta,v,B,S)|}}+O(2^{-(s+1)j})\\
        ={}&(2\uppi)^{\frac{n+1}2}2^{-sj}\e^{\i\uppi\iota\frac{n-1}4}\frac{\chi^\iota_\kappa(\zeta)\,\ta^{s,\iota}_{j,\kappa}(\lambda_*,w_*,Y_*,v,B,S)}{(2\lambda_*)^{\frac{n-1}2}S}+O(2^{-(s+1)j}),
    \end{align*}
    where the last equality follows from \eqref{eq:S4detphase}. On $\supp\chi^\iota_\kappa$ we have $Q_\kappa(\zeta)\sim 1$. For $\kappa\leq\kappa_0$, we write
    \begin{align*}
        Y_*=B+\frac{S|\zeta'|^2}
        {2Q_\kappa(\zeta)(Q_\kappa(\zeta)+\iota\zeta_n)}.
    \end{align*}
    Since $\iota\zeta_n\gtrsim 1$ on $\supp\chi^\iota_\kappa$, the critical point and all its derivatives in $(\zeta,v,B,S)$ are uniformly bounded. For $\kappa>\kappa_0$, the same bounds follow directly from \eqref{eq:S4criticalpoint}. In view of \eqref{eq:S4detphase}, stationary phase with parameters near the critical point and integration by parts away from it show that the remainder in the above expansion is $O_{\alpha,\gamma}(2^{-(s+1)j})$ after applying $\partial_\zeta^\gamma\partial_{v,B,S}^\alpha$. Since $\zeta=2^{-j}\eta$, each $\eta$-derivative contributes a factor of $2^{-j}$, which yields the desired symbol estimate \eqref{eq:S4ampsymest}.

    It remains to estimate the error term $E_{j,\kappa}(v,B,S,w,Y)$. To this end we define
    \begin{align*}
        r^\iota_{j,\kappa}(\eta,v,B,S):=2^{\left(\frac{n+1}2-s\right)j}(1-\chi^\iota_\kappa(2^{-j}\eta))\,b^{s,\iota}_{j,\kappa}(\eta,v,B,S).
    \end{align*}
    In view of \eqref{eq:S4nondegphaest}, we integrate by parts to obtain that
    \begin{align*}
        |\partial^\alpha_\eta r^\iota_{j,\kappa}(\eta,v,B,S)|\lesssim_{\alpha,M,N}2^{-Mj}(1+2^{-j}|\eta|)^{-N}\qquad\text{for all }M,N\geq 0.
    \end{align*}
    Thus
    \begin{align*}
        E_{j,\kappa}(v,B,S,w,Y)=\sum_{\iota\in\{-1,1\}}\int_{\bR^n}\e^{-\i(w,Y)\cdot\eta}r^\iota_{j,\kappa}(\eta,v,B,S)\,\d\eta
    \end{align*}
    satisfies the desired estimate \eqref{eq:S4errkerest} by integration by parts.
\end{proof}

\begin{proof}[Proof of Proposition~\ref{prop:S4LSOIO}]
    In view of Lemma~\ref{lem:S4RFIO} and Schur's test, for all $1\leq p\leq\infty$, we have
    \begin{align}\label{eq:S4errtermLp}
        \left\|\int_{\bR^n}E_{j,\kappa}(\cdot,w,Y)\,f(w,Y)\,\d w\d Y\right\|_{L^p(\cZ)}\lesssim_N 2^{-Nj}\|f\|_{L^p(\bR^{n-1}\times\bR)}.
    \end{align}
    Thus it remains to show that
    \begin{align}\label{eq:S4LSmainterm}
        \|\cR^{s,\iota}_{j,\kappa}(f)\|_{L^{p_n}(\cZ)}\lesssim_\varepsilon 2^{(\varepsilon-s)j}\|f\|_{L^{p_n}(\bR^{n-1}\times \bR)}
    \end{align}
    for every $\iota=-1$ and $1$, where
    \begin{align}\label{eq:S4Riotadef}
        \cR^{s,\iota}_{j,\kappa}(f)(v,B,S):=\int_{\bR^n}\e^{\i(v,B)\cdot\eta+\i Sq^\iota_\kappa(\eta)}A^{s,\iota}_{j,\kappa}(\eta,v,B,S)\,\hf(\eta)\,\d\eta.
    \end{align}

    We first set
    \begin{align*}
        V^\iota_{j,\kappa}(f)(v,B,S):=\int_{\bR^n}\e^{\i[(v,B)\cdot\eta+Sq^\iota_\kappa(\eta)]}\chi^\iota_{j,\kappa}(\eta)\,\hf(\eta)\,\d\eta,
    \end{align*}
    where $\chi^\iota_{j,\kappa}\in C^\infty_c(\bR^n)$ is supported in the set obtained from \eqref{eq:S4defGamma} by replacing $(c_1,c_2,c_3)$ with $(c_1/2,2c_2,c_3/2)$, such that $\chi^\iota_{j,\kappa}\equiv 1$ on $\Gamma^\iota_{j,\kappa}$. In addition, for each $\iota=-1$ and $1$, the cutoffs $\chi^\iota_{j,\kappa}(2^j\cdot)$ can be chosen as a fixed cutoff in each of the two ranges $\kappa\leq\kappa_0$ and $\kappa>\kappa_0$. We claim that the estimate
    \begin{align}\label{eq:S4staFIOest}
        \|V^\iota_{j,\kappa}(f)\|_{L^{p_n}(\cZ)}\lesssim_\varepsilon 2^{\varepsilon j}\|f\|_{L^{p_n}(\bR^{n-1}\times \bR)}
    \end{align}
    implies the desired estimate \eqref{eq:S4LSmainterm}.

    To see this, since $2^{sj}A^{s,\iota}_{j,\kappa}(2^j\cdot,v,B,S)$ is supported in a compact set in some cube $(-C,C)^n$, we can extend it into a periodic function from $[-C,C]^n$, with period $2C$ in each frequency component, and expand it in a Fourier series:
    \begin{align*}
        2^{sj}A^{s,\iota}_{j,\kappa}(2^j\eta,v,B,S)=\psi(\eta)\sum_{\bk\in\bZ^n}c^{s,\iota}_{j,\kappa}(\bk;v,B,S)\,\e^{\i\frac{\uppi\bk}C\cdot\eta},
    \end{align*}
    where $\psi\in C^\infty_c([-C,C]^n)$ with $\psi\equiv 1$ on $\supp A^{s,\iota}_{j,\kappa}(2^j\cdot,v,B,S)$, and the Fourier coefficients satisfy
    \begin{align}\label{eq:S4Foucoedecay}
        \sup_{v,B,S}|c^{s,\iota}_{j,\kappa}(\bk;v,B,S)|\lesssim_N (1+|\bk|)^{-N}\qquad\text{for every }N\geq 0.
    \end{align}
    Then
    \begin{align*}
        \cR^{s,\iota}_{j,\kappa}(f)(v,B,S)=2^{-sj}\sum_{\bk\in\mathbb Z^n}c^{s,\iota}_{j,\kappa}(\bk;v,B,S)\int_{\bR^n}\e^{\i[(v,B)\cdot\eta+Sq^\iota_\kappa(\eta)]}\chi^\iota_{j,\kappa}(\eta)\,\widehat{f_{j,\bk}}(\eta)\,\d\eta,
    \end{align*}
    where
    \begin{align*}
        \widehat{f_{j,\bk}}(\eta)=\psi(2^{-j}\eta)\,\e^{\i\frac{\uppi\bk}{C2^j}\cdot\eta}\hf=\left(\psi(-\i2^{-j}\nabla)\left[f\!\left(\cdot+\frac{\uppi\bk}{C2^j}\right)\right]\right)\sphat(\eta).
    \end{align*}
    It then follows from \eqref{eq:S4staFIOest} and \eqref{eq:S4Foucoedecay} as well as the H\"ormander--Mikhlin multiplier theorem (cf. \cite[Theorem~6.2.7]{Gra14GTM249}) that the desired estimate \eqref{eq:S4LSmainterm} holds.

    It remains to show that Hypothesis~\ref{hypo:EuLS} implies \eqref{eq:S4staFIOest}. We set
    \begin{align*}
        L=\frac1{2\kappa^2},\qquad x'=\frac v\kappa, \qquad x_n=B+t, \qquad G(x',x_n)=f(v,x_n),\qquad t=LS.
    \end{align*}
    In addition, with $(\xi',\xi_n)=(\kappa\eta',\eta_n)$, we have
    \begin{align*}
        (v,B)\cdot\eta+Sq^\iota_\kappa(\eta)&=\kappa x'\cdot\frac{\xi'}\kappa+(x_n-t)\xi_n+t(\xi_n-\iota|\xi|)=x\cdot\xi-\iota t|\xi|
    \end{align*}
    and
    \begin{align*}
        \widehat G(\xi)=\kappa^{-(n-1)}\hf(\eta).
    \end{align*}
    If $\eta\in\supp \chi^\iota_{j,\kappa}$, then since $0<\kappa\lesssim 1$,
    \begin{align*}
        |\eta|\gtrsim |\xi|\geq\begin{cases}
            |\eta_n|\gtrsim |\eta|&\text{for }\kappa\leq \kappa_0,\\
            \min\{1,\kappa_0\}|\eta|&\text{for }\kappa>\kappa_0,
        \end{cases}
    \end{align*}
    i.e., $|\xi|\sim|\eta|$.

    Suppose $[S_0,S_1]\subset\bR_+$ is an interval containing the $S$-projection of $\cZ$. Then $(v,B,S)\in\cZ$ implies $t\in [LS_0,LS_1]$. Note that $\d v\d B\d S=2\kappa^{n+1}\d x\d t$ and that $\d\eta=\kappa^{-(n-1)}\d\xi$. We set $\tchi^\iota_{j,\kappa}(\xi):=\chi^\iota_{j,\kappa}(\eta)$ and write
    \begin{align*}
        &\|V^\iota_{j,\kappa}(f)\|^{p_n}_{L^{p_n}(\cZ)}\\
        &\qquad\lesssim\kappa^{n+1}\int_{LS_0}^{LS_1}\left\|\int_{\bR^n}\e^{\i[(\cdot)\cdot\xi-\iota t|\xi|]}\tchi^\iota_{j,\kappa}(\xi)\,\widehat G(\xi)\,\d\xi\right\|^{p_n}_{L^{p_n}(\bR^n)}\d t\\
        &\qquad\lesssim \kappa^{n+1}\sum_{\ell=\lfloor\log_2(LS_0)\rfloor}^{\lceil\log_2(LS_1)\rceil}2^{(n+1)\ell}\int_1^2\left\|\e^{-\i\iota t\sqrt{-\Delta_{\bR^n}}}[\tchi^\iota_{j,\kappa}(-\i2^{-\ell}\nabla)\,\big(G(2^\ell\cdot)\big)]\right\|^{p_n}_{L^{p_n}(\bR^n)}\d t\\
        &\qquad\lesssim_\varepsilon\kappa^{n+1}\sum_{\ell=\lfloor\log_2(LS_0)\rfloor}^{\lceil\log_2(LS_1)\rceil}2^{(n+1)\ell}\|\tchi^\iota_{j,\kappa}(-\i2^{-\ell}\nabla)[G(2^\ell\cdot)]\|^{p_n}_{W^{p_n}_\varepsilon(\bR^n)},
    \end{align*}    
    where the last inequality follows from Hypothesis~\ref{hypo:EuLS}.
    
    Let $U_\kappa(f)(x',x_n)=f(\kappa x',x_n)$. Then since
    \begin{align*}
        \tchi^\iota_{j,\kappa}(-\i2^{-\ell}\nabla)=U_\kappa\,\chi^\iota_{j,\kappa}(-\i2^{-\ell}\nabla)\,U_\kappa^{-1},
    \end{align*}
    by the H\"ormander multiplier theorem (\cite[Theorem~6.2.7]{Gra14GTM249}) and frequency localization, we have
    \begin{align*}
        \|\tchi^\iota_{j,\kappa}(-\i2^{-\ell}\nabla)[G(2^\ell\cdot)]\|_{W^p_\varepsilon(\bR^n)}\lesssim(1+2^{\ell+j})^\varepsilon2^{-\frac np\ell}\|G\|_{L^p(\bR^n)}
    \end{align*}
    for every $1<p<\infty$. In consequence,
    \begin{align*}
        &\|V^\iota_{j,\kappa}(f)\|^{p_n}_{L^{p_n}(\cZ)}\\
        &\qquad\lesssim \kappa^{n+1}\|G\|^{p_n}_{L^{p_n}(\bR^n)}\sum_{\ell=\lfloor\log_2(LS_0)\rfloor}^{\lceil\log_2(LS_1)\rceil}2^\ell(1+2^{\ell+j})^{\varepsilon p_n}\\
        &\qquad\lesssim(1+2^j\kappa^{-2})^{\varepsilon p_n}\|f\|^{p_n}_{L^{p_n}(\bR^n)}.
    \end{align*}
    In other words, we have
    \begin{align}\label{eq:S4Vest}
        \|V^\iota_{j,\kappa}(f)\|_{L^{p_n}(\cZ)}\lesssim_\varepsilon(1+2^j\kappa^{-2})^\varepsilon\|f\|_{L^{p_n}(\bR^n)}.
    \end{align}
    Set $h:=c2^{-j/2}$ with $c>0$ sufficiently small to be determined. For $\kappa\geq h$, \eqref{eq:S4Vest} indicates that
    \begin{align}\label{eq:S4Vestklarge}
        \|V^\iota_{j,\kappa}(f)\|_{L^{p_n}(\cZ)}\lesssim_\varepsilon 2^{2\varepsilon j}\|f\|_{L^{p_n}(\bR^n)}.
    \end{align}

    Finally, for $0<\kappa<h$, we choose $c$ such that $h\leq\kappa_0$ and that $\chi^\iota_{j,\kappa}=\chi^\iota_{j,h}$, and rewrite
    \begin{align*}
        V^\iota_{j,\kappa}(f)(v,B,S)=\int_{\bR^n}\e^{\i[(v,B)\cdot\eta+Sq^\iota_h(\eta)]}\big(\underbrace{\e^{\i S[q^\iota_\kappa(\eta)-q^\iota_h(\eta)]}\chi^\iota_{j,h}(\eta)}_{\chi^{\iota,0}_{j,\kappa}(\eta,S)}\big)\,\hf(\eta)\,\d\eta.
    \end{align*}
    Let $\beta^\iota\in C^\infty_c(\bR^n)$ be supported in a slightly larger conic sector of the annulus on which $\iota\zeta_n\gtrsim|\zeta|$, such that $\beta^\iota\equiv 1$ on $\supp\chi^\iota_{j,h}(2^j\cdot)$. Since
    \begin{align*}
        \partial_\kappa q^\iota_\kappa(\eta)=-\partial_\kappa\!\left(\frac{|\eta'|^2}{2(\eta_n+\iota Q_\kappa(\eta))}\right)=\frac{\iota\kappa|\eta'|^4}{2Q_\kappa(\eta)\,(\eta_n+\iota Q_\kappa(\eta))^2},
    \end{align*}
    it follows that $|\partial^\gamma_\eta\partial_\kappa q^\iota_\kappa(\eta)|\lesssim \kappa 2^{(1-|\gamma|)j}$ on $\supp \beta^\iota(2^{-j}\cdot)$ and thus
    \begin{align}\label{eq:S4qdiffderi}
        |\partial^\gamma_\eta[q^\iota_\kappa(\eta)-q^\iota_h(\eta)]|\lesssim (h^2-\kappa^2)2^{(1-|\gamma|)j}\lesssim 2^{-|\gamma|j}.
    \end{align}

    We expand
    \begin{align*}
        \beta^\iota(\zeta)\,\e^{\i S[q^\iota_\kappa(2^j\zeta)-q^\iota_h(2^j\zeta)]}
    \end{align*}
    in a Fourier series on a cube containing its support in its interior.
    It follows from \eqref{eq:S4qdiffderi} that its Fourier coefficients decay rapidly, uniformly in $S\in [S_0,S_1]$. Arguing as in the proof that \eqref{eq:S4staFIOest} implies \eqref{eq:S4LSmainterm}, we derive that the operator
    \begin{align*}
        V^{\iota,0}_{j,h,\kappa}(f)(v,B,S):=\int\e^{\i[(v,B)\cdot\eta+Sq^\iota_h(\eta)]}\chi^{\iota,0}_{j,\kappa}(\eta,S)\,\hf(\eta)\,\d\eta
    \end{align*}
    satisfies
    \begin{align*}
        \|V^\iota_{j,\kappa}(f)\|_{L^{p_n}(\cZ)}=\|V^{\iota,0}_{j,h,\kappa}(f)\|_{L^{p_n}(\cZ)}\lesssim_\varepsilon (1+2^jh^{-2})^\varepsilon\|f\|_{L^{p_n}(\bR^n)}\lesssim 2^{2\varepsilon j}\|f\|_{L^{p_n}(\bR^n)}.
    \end{align*}
    This gives the same bound for $0<\kappa<h$ as \eqref{eq:S4Vestklarge}. 
    
    In conclusion, by the arbitrariness of $\varepsilon$, \eqref{eq:S4staFIOest} is proved.
\end{proof}

\begin{proof}[Proof of Proposition~\ref{prop:S4localized}\eqref{prop:S4localized(2)}]
    In view of \eqref{eq:S4meachange} as well as Propositions~\ref{prop:S4rewrite} and~\ref{prop:S4LSOIO},
    \begin{align*}
        {}&\left(\int_T^{T+1}\|\cT^{s,\nu}_{T,t,j,k}(f)(v,X)\|^{p_n}_{L^{p_n}(\bH^n)}\d t\right)^{\frac1{p_n}}\\
        &\qquad\lesssim\e^{-\frac{n-1}2T}\e^{\frac2{p_n}k}\int_{\bR}|\widehat\chi(\rho)|\,\|\cR^{s,\nu}_{j,\kappa}(\widetilde f_\rho)\|_{L^{p_n}(\cZ)}\d\rho\\
        &\qquad\lesssim_\varepsilon\e^{-\frac{n-1}2T}\e^{\frac2{p_n}k}2^{(\varepsilon-s)j}\|\widehat\chi\|_{L^1(\bR)}\|f\|_{L^{p_n}(\cV)}\\
        &\qquad\lesssim\e^{-\frac{n-1}2T}\e^{\frac2{p_n}k}2^{(\varepsilon-s)j}\|f\|_{L^{p_n}(\bH^n)},
    \end{align*}
    as desired.
\end{proof}

\section{Proofs of the main results}\label{sec:5}

The optimality of the exponential growth rates in Theorem~\ref{thm:main} and Corollary~\ref{coro:main} follows from the argument in the proof of \cite[Proposition~3.2]{CDWY26radial}. It therefore suffices to prove the estimates.

\begin{proof}[Proof of Theorem~\ref{thm:main}]
    Suppose Hypothesis~\ref{hypo:EuLS} holds. Note that the solution $u$ to equation \eqref{eq:S1hyperwave} is given by
    \begin{align*}
        u(t,x)=\cos(tD)(f)(x)+\frac{\sin(tD)}D(g)(x).
    \end{align*}
    Combining Theorem~\ref{thm:S3main} with $L=11$ for $0\leq T\leq 10$ and Theorem~\ref{thm:S4LSmain} for $T\geq 10$, we obtain that for all $T\geq 0$ and $\gamma>0$,
    \begin{align}\label{eq:S5cosLS}
        \left(\int_T^{T+1}\left\|\cos(tD)(f)\right\|^{p_n}_{L^{p_n}(\bH^n)}\d t\right)^{\frac1{p_n}}\lesssim_\gamma\e^{\frac T{p_n}}\|f\|_{W^{p_n}_\gamma(\bH^n)}.
    \end{align}

    Now it remains to show that for $T\geq 0$ and $\gamma>0$,
    \begin{align}\label{eq:S5sinLS}
        \left(\int_T^{T+1}\left\|\frac{\sin(tD)}D(g)\right\|^{p_n}_{L^{p_n}(\bH^n)}\d t\right)^{\frac1{p_n}}\lesssim_\gamma\e^{\frac T{p_n}}\|g\|_{W^{p_n}_{\gamma-1}(\bH^n)}.
    \end{align}

    To this end, let $\chi\in C^\infty_c((-1,1))$ be an even function with $\chi\equiv 1$ near $0$ and $H_\chi$ be the ``localized Hilbert transform'' on $\bR$ given by convolution with $\pv\,\chi(s)/(\uppi s)$. We set
    \begin{align*}
        m(\lambda):=\frac1\uppi\int_{\bR}\chi(s)\,\frac{\sin s\lambda}s \,\d s,\qquad R(\lambda):=1-\frac{\lambda\,m(\lambda)}{\sqrt{\lambda^2+\frac{(n-1)^2}4}}.
    \end{align*}
    Since
    \begin{align*}
        H_\chi(\cos(\cdot\lambda))(t)=\frac1\uppi\pv\int_{\bR}\frac{\chi(s)}s\,\cos((t-s)\lambda)\,\d s=m(\lambda)\,\sin(t\lambda),
    \end{align*}
    it follows that
    \begin{align*}
        \frac{\sin(tD)}D(g)(x)=H_\chi\!\left[\cos(\cdot D)\,(-\Delta_{\bH^n})^{-\frac12}(g)(x)\right](t)+R(D)\frac{\sin(tD)}D(g)(x).
    \end{align*}
    The classical Calder\'on--Zygmund theory implies that $H_\chi$ is bounded on $L^{p_n}(\bR)$. Since $\supp\chi\subset (-1,1)$, by \eqref{eq:S5cosLS} and the evenness of $\cos(tD)$ in $t$, we have
    \begin{align*}
        &\int_{\bH^n}\int_{T}^{T+1}\left|H_\chi\!\left[\cos(\cdot D)\,(-\Delta_{\bH^n})^{-\frac12}(g)(x)\right]\!(t)\right|^{p_n}\d t\d V(x)\\
        &\qquad\lesssim \int_{T-1}^{T+2}\|\cos(tD)\,(-\Delta_{\bH^n})^{-\frac12}(g)\|^{p_n}_{L^{p_n}(\bH^n)}\d t\lesssim_\gamma\e^T\|g\|^{p_n}_{W^{p_n}_{\gamma-1}(\bH^n)}.
    \end{align*}
    On the other hand, since $m'(\lambda)=\widehat\chi(\lambda)/\uppi$ and $m(0)=0$, $m$ is an odd entire function satisfying
    \begin{align*}
        m(\lambda)=\sgn(\Real\lambda)+O_{\vartheta,N}(|\Real\lambda|^{-N})\qquad\text{as }|\Real\lambda|\to\infty,\text{ uniformly in }|\Imaginary\lambda|\leq\vartheta.
    \end{align*}
    It then follows that $R$ is an even function holomorphic in $\{\lambda\in\bC:|\Imaginary\lambda|<(n-1)/2\}$ satisfying
    \begin{align*}
        |R^{(k)}(\lambda)|\lesssim_{k,\vartheta}(1+|\Real\lambda|)^{-2-k},\qquad|\Imaginary\lambda|\leq\vartheta<\frac{n-1}2.
    \end{align*}
    We write
    \begin{align*}
        R(D)\frac{\sin(tD)}D(g)(x)=\int_0^tR(D)\cos(\tau D)(g)(x)\,\d \tau.
    \end{align*}
    Since the multiplier $\left(\lambda^2+\tfrac{(n-1)^2}4\right)^{(1-\gamma)/2}R(\lambda)$ has order $-1-\gamma<-1/p_n$, for $t\in[T,T+1]$ we have
    \begin{align*}
        \left\|R(D)\frac{\sin(tD)}D(g)\right\|_{L^{p_n}(\bH^n)}&\leq\int_0^{T+1}\|R(D)\cos(\tau D)(g)\|_{L^{p_n}(\bH^n)}\d \tau\\
        &\lesssim\e^\frac T{p_n}\|g\|_{W^{p_n}_{\gamma-1}(\bH^n)},
    \end{align*}
    where we use \cite[Theorem~A]{Ion00FIO} in the last inequality. This proves \eqref{eq:S5sinLS} and completes the proof of Theorem~\ref{thm:main}.
\end{proof}

\begin{proof}[Proof of Corollary~\ref{coro:main}]
    Suppose Hypothesis~\ref{hypo:EuLS} holds. In view of \cite[Corollary~1]{Ion00FIO} with $g=0$, for all $T\geq 0$ and $2\leq p<\infty$,
    \begin{align*}
        \left(\int_T^{T+1}\|\cos(tD)(f)\|^p_{L^p(\bH^n)}\d t\right)^{\frac1p}\lesssim_p \e^{\alpha(p,n)\, T}\|f\|_{W^p_{\alpha(p,n)}(\bH^n)}.
    \end{align*}
    By interpolation with \eqref{eq:S5cosLS}, for all $2<p<\infty$ we have
    \begin{align*}
        \left(\int_T^{T+1}\|\cos(tD)(f)\|^p_{L^p(\bH^n)}\d t\right)^{\frac1p}\lesssim_{p,\gamma} \e^{\alpha(p,n)\, T}\|f\|_{W^p_\gamma(\bH^n)},
    \end{align*}
    where $\gamma$ is as in \eqref{eq:S1gamma}. In addition, since the localized Hilbert transform $H_\chi$ is bounded on $L^p(\bR)$ for all $2<p<\infty$ and the multiplier $\left(\lambda^2+\tfrac{(n-1)^2}4\right)^{(1-\gamma)/2}R(\lambda)$ has order $-1-\gamma<-\alpha(p,n)$, we may apply an argument similar to the proof of \eqref{eq:S5sinLS} to obtain
    \begin{equation*}
        \left(\int_T^{T+1}\left\|\frac{\sin(tD)}D(g)\right\|^p_{L^p(\bH^n)}\d t\right)^{\frac1p}\lesssim_{p,\gamma} \e^{\alpha(p,n)\, T}\|g\|_{W^p_{\gamma-1}(\bH^n)}.\qedhere
    \end{equation*}
\end{proof}

\section*{}

\subsection*{Declaration of AI usage}

During the preparation of the manuscript, the author used GPT-6 Astra for assistance with concrete computations and language editing. The author takes responsibility for the mathematical arguments and the final content of the paper.

\subsection*{Acknowledgments}

The authors were supported by National Key R$\&$D Program of China (No. 2022YFA1005700) and by NNSF of China (No. 12571111).

% \bibliographystyle{amsplain-modified}
% \bibliography{references}

\end{document}